\documentclass[11pt]{amsart}
\usepackage{amsmath,amssymb,mathtools}
\usepackage[letterpaper,textwidth=5.75in,textheight=8.6in,centering]{geometry}
\usepackage[hidelinks,bookmarks=false,pdfauthor={Bach Nguyen and TBA},pdftitle={Poisson Structures on the Centers of Modular Yangians}]{hyperref}
\numberwithin{equation}{section}

\newtheorem{theorem}{Theorem}[section]
\newtheorem{proposition}[theorem]{Proposition}
\newtheorem{lemma}[theorem]{Lemma}
\newtheorem{corollary}[theorem]{Corollary}
\theoremstyle{remark}
\newtheorem{remark}[theorem]{Remark}
\newtheorem{example}[theorem]{Example}
\newcommand{\kk}{\Bbbk}
\newcommand{\ZZ}{\mathbb{Z}}
\newcommand{\FF}{\mathbb{F}}
\newcommand{\gl}{\mathfrak{gl}}
\newcommand{\gr}{\operatorname{gr}}
\newcommand{\ev}{\operatorname{ev}}
\newcommand{\HC}{\mathrm{HC}}
\newcommand{\Spec}{\operatorname{Spec}}
\newcommand{\tr}{\operatorname{tr}}
\newcommand{\qdet}{\operatorname{qdet}}
\newcommand{\cS}{\mathcal{S}}
\newcommand{\cG}{\mathcal{G}}
\newcommand{\cO}{\mathcal{O}}

\newcommand{\ad}{\operatorname{ad}}
\newcommand{\PZ}{\operatorname{PZ}}
\title[Poisson structures on the centers of modular Yangians]{Poisson structures on the centers of modular Yangians}
\author{Bach Nguyen}
\address{Xavier University of Louisiana, New Orleans, Louisiana, U.S.A.}
\email{bnguye22@xula.edu}
\author{Prasad Senesi}
\address{Baltimore, Maryland, U.S.A.}
\email{senesi2007@gmail.com}
\subjclass[2020]{Primary 17B37; Secondary 17B50, 17B63, 53D17.}
\keywords{Modular Yangians, $p$-centers, Poisson algebras, Poisson--Lie groups, finite $W$-algebras, Smith normal forms}
\begin{document}
\raggedbottom
\begin{abstract}
We compute the divided-commutator Poisson bracket on the center of the type $A$ Yangian in characteristic $p>0$. In the Artin--Schreier coordinate $z=u^p-u$, the $p$-center is a Poisson Hopf algebra with the negative rational $r$-matrix bracket. We determine its infinite- and finite-level Poisson centers, establish exact Gauss norm identities, and construct a Frobenius-constant Rees lift. Using baby comultiplications and generic \'etaleness of the classical Miura morphism, we identify the $p$-center of a truncated shifted Yangian with the natural $p$-center of the corresponding finite $W$-algebra. We also realize shifted $p$-centers by coisotropic quotients and determine the Poisson truncation ideal. Finally, we describe the Poisson rank strata of monic matrix polynomials by Smith invariant factors and give an explicit smoothness and Azumaya criterion for full central characters of type $A$ finite $W$-algebras.
\end{abstract}
\maketitle

\section{Introduction}
\subsection{Background and context}
Let $\kk$ be an algebraically closed field of characteristic $p>0$. The center of an algebra obtained by reduction from characteristic zero can carry a Poisson bracket obtained by dividing commutators of integral lifts by $p$. For the enveloping algebra of the Lie algebra of an algebraic group, Kac and Radul \cite[Corollary 1, p.~83]{KR} computed this bracket on the $p$-center in terms of the Lie--Poisson structure. They divide by $p!$; our convention, division by $p$, gives the negative bracket by Wilson's theorem. A related approach to centers of specialized quantum algebras underlies the theory of Poisson orders \cite{BG,NTY}; see also \cite{T}.

Let $Y_n$ be the Yangian of $\gl_n$ over $\kk$. Brundan and Topley \cite{BT} describe its center as generated by the Harish--Chandra center $Z_{\HC}(Y_n)$ and a polynomial $p$-center $Z_p(Y_n)$. Their results include explicit RTT and Drinfeld generators and the identification of the loop associated graded $p$-center with that of $U(\gl_n[t])$. These statements describe the commutative algebra and its leading symbols, but they do not determine the divided-commutator bracket at the Yangian specialization. Our starting point is to compute that bracket exactly. We use an entrywise norm of the RTT matrix, a coproduct identity and iterated evaluations, which detect all coefficients and reduce the computation to the formula of Kac--Radul.

There is a second question that arises from the theory of finite $W$-algebras. In type $A$, the Brundan--Kleshchev realization \cite{BK}, and its integral and modular forms \cite{GTM,GT}, identify a truncated shifted Yangian with a finite $W$-algebra. Goodwin and Topley \cite{GT} identify the restricted quotients and ask whether the underlying $p$-central subalgebras themselves correspond. The precise comparison is important here: an identification of the subalgebras transports Poisson brackets and all $p$-central characters, not only the trivial character. Our approach is to exploit the baby comultiplications on normalized central series and a separability argument for the finite Miura morphism.

Shifted Yangians quantize affine Grassmannian slices \cite{KWWY,BFN}; the quantum Mirkovi\'c--Vybornov isomorphism \cite{WWY} relates these quantizations to type $A$ parabolic $W$-algebras. Frobenius-constant quantizations in positive characteristic are studied in \cite{BezKal,Lon}. Our focus is the integral RTT form, its divided-commutator bracket, and the natural $p$-center of the full finite $W$-algebra.

\subsection{Poisson--Lie structure and Casimirs}
Let $T_{ij}^{(r)}$ denote the RTT generators of $Y_n$, and set
\begin{equation}\label{eq:T}
 T_{ij}(u)=\delta_{ij}+\sum_{r>0}T_{ij}^{(r)}u^{-r},\qquad
 S_{ij}(u)=\prod_{a=0}^{p-1}T_{ij}(u-a).
\end{equation}
The coefficients of $S_{ij}(u)$ belong to $Z_p(Y_n)$ by \cite[Lemma 6.8]{BT}. Since the factors in the second expression in \eqref{eq:T} commute, the series is invariant under $u\mapsto u+1$. We use this invariance to introduce a different system of generators of the $p$-center by setting
\begin{equation}\label{eq:AS}
 z=u^p-u,\qquad S_{ij}(u)=\cS_{ij}(z)=\delta_{ij}+\sum_{r>0}s_{ij}^{(r)}z^{-r}.
\end{equation}
Let $\{-,-\}$ denote the Poisson bracket on $Z(Y_n)$ coming from the integral RTT form, with the sign convention $\{a,b\}=p^{-1}[\widetilde a,\widetilde b]\bmod p$ over the prime field, extended $\kk$-bilinearly.

\begin{theorem}\label{thm:main}
The following hold for all $n\geq 1$ and all primes $p$.
\begin{enumerate}
\item The subalgebra $Z_{\HC}(Y_n)$ is contained in the Poisson center of $Z(Y_n)$.
\item The subalgebra $Z_p(Y_n)$ is a Poisson Hopf subalgebra of $Z(Y_n)$, with coproduct and Poisson bracket given by
\begin{align}
 \Delta(\cS_{ij}(z))&=\sum_{a=1}^n\cS_{ia}(z)\otimes\cS_{aj}(z),\label{eq:mainco}\\
 (z-w)\{\cS_{ij}(z),\cS_{kl}(w)\}
 &=\cS_{kj}(w)\cS_{il}(z)-\cS_{kj}(z)\cS_{il}(w).\label{eq:main}
\end{align}
\item The identification $\gr Z_p(Y_n)\cong Z_p(U(\gl_n[t]))$ of \cite{BT} is an isomorphism of Poisson algebras, where the right hand side is equipped with the Kac--Radul bracket.
\end{enumerate}
\end{theorem}

Denote by $\cG$ the affine group scheme whose points over a commutative $\kk$-algebra $A$ are the matrices
\[
 I_n+\sum_{r>0}M_r z^{-r},\qquad M_r\in\operatorname{Mat}_n(A),
\]
with multiplication of power series. Its coordinate algebra is a polynomial algebra in the entries of the matrices $M_r$. Let $L(z)$ denote the matrix of coordinate functions, let $P$ be the permutation of the two tensor factors of $\kk^n\otimes\kk^n$, and use the notation $L_1(z)=L(z)\otimes I_n$ and $L_2(w)=I_n\otimes L(w)$. Theorem \ref{thm:main} identifies $Z_p(Y_n)$ with $\cO(\cG)$ equipped with the Poisson structure
\begin{equation}\label{eq:rmatintro}
 (z-w)\{L_1(z),L_2(w)\}=-[P,L_1(z)L_2(w)].
\end{equation}
In particular, $\Spec Z_p(Y_n)$ is a Poisson--Lie group (in the affine group scheme sense). No restriction on $p$ relative to $n$ is required.

Let $C(u)=\qdet T(u)$ and $BC(u)=\prod_{a=0}^{p-1}C(u-a)$. The following identity realizes the intersection computed in \cite{BT} as the determinant subalgebra of $\cO(\cG)$.

\begin{theorem}\label{thm:detintro}
One has the identity
\begin{equation}\label{eq:detintro}
 \det\cS(u^p-u)=BC(u).
\end{equation}
Under the identification $Z_p(Y_n)\cong\cO(\cG)$, the intersection $Z_{\HC}(Y_n)\cap Z_p(Y_n)$ is the subalgebra generated by the coefficients of $\det L(z)$. Moreover, multiplication induces an isomorphism of Poisson algebras
\begin{equation}\label{eq:tensorintro}
 Z_{\HC}(Y_n)\otimes_{Z_{\HC}(Y_n)\cap Z_p(Y_n)}Z_p(Y_n)\ \xrightarrow{\sim}\ Z(Y_n),
\end{equation}
where $Z_{\HC}(Y_n)$ has the zero Poisson bracket.
\end{theorem}

Our next result determines all the Casimirs of the infinite-dimensional center. As usual, $R^p$ denotes the subalgebra of $p$th powers of a commutative $\kk$-algebra $R$ and $\PZ(R)$ denotes its Poisson center.

\begin{theorem}\label{thm:casimirs}
Let $D(z)=\det\cS(z)=1+\sum_{r>0}d_rz^{-r}$. Then
\begin{align}
 \PZ(Z_p(Y_n))&=Z_p(Y_n)^p[d_r\mid r>0],\label{eq:cas-p}\\
 \PZ(Z(Y_n))&=Z_{\HC}(Y_n)Z_p(Y_n)^p.\label{eq:cas-full}
\end{align}
\end{theorem}

The proof uses a highest-coefficient argument in polynomial coordinates adapted to the determinant. At finite level a different argument is needed. For $m\geq1$, let $A_m$ be the quotient of $Z_p(Y_n)$ obtained by setting $s_{ij}^{(r)}=0$ for $r>m$. Let $P_m(z)=z^m\cS(z)$ in this quotient, and write $\det P_m(z)=z^{nm}+\sum_{i=1}^{nm}d_{m,i}z^{nm-i}$.

\begin{theorem}\label{thm:finite}
The quotient $A_m$ is a Poisson algebra isomorphic to the image of $Z_p(Y_n)$ in the level-$m$ RTT truncation of $Y_n$, with its induced divided-commutator bracket. Its underlying algebra is the polynomial coordinate algebra of monic $n\times n$ matrix polynomials of degree $m$. Its Poisson bivector has generic rank $mn(n-1)$, and
\begin{equation}\label{eq:finite-center-intro}
 \PZ(A_m)=A_m^p[d_{m,1},\ldots,d_{m,nm}].
\end{equation}
\end{theorem}

Shapiro \cite{Sh} studies the corresponding rational Poisson varieties in characteristic zero. The positive-characteristic Casimirs require a different argument, involving the generic rank, the critical locus of the determinant map and normality of a finite purely inseparable algebra. The realization by truncated Yangians concerns the divided-commutator bracket itself, not only a characteristic-zero semiclassical limit.

\subsection{Shifted centers}
For a shift matrix $\sigma$ (defined in Sect.~\ref{sec:shifted}), the centralizer of the embedded shifted Yangian in the unshifted Yangian is the center of the latter. We use this to prove the intersection formula
\[
 Z_p(Y_n(\sigma))=Y_n(\sigma)\cap Z_p(Y_n)
\]
and show that this is a Poisson subalgebra. In Theorem~\ref{thm:shift}, with $H_\sigma=Z_p(Y_n(\sigma))\cap Z_{\HC}(Y_n(\sigma))$, we also determine both Poisson centers:
\begin{align*}
 \PZ(Z_p(Y_n(\sigma)))&=H_\sigma Z_p(Y_n(\sigma))^p,\\
 \PZ(Z(Y_n(\sigma)))&=Z_{\HC}(Y_n(\sigma))Z_p(Y_n(\sigma))^p.
\end{align*}
The bracket descends to the $p$-centers of all admissible shifted truncations.

\subsection{Frobenius compatibility and geometric realizations}
The exact bracket in Theorem~\ref{thm:main} allows us to go beyond the leading loop symbols. In particular, if $E_{a;ij}^{(r)}$ denotes an adjacent upper parabolic root generator and $h$ is a nonnegative shift, then the normalized tail satisfies
\[
 \left(\sum_{r>h}E_{a;ij}^{(r)}u^{h-r}\right)^p
 =\sum_{r>h}(E_{a;ij}^{(r)})^p(u^p-u)^{h-r}.
\]
There is an analogous lower-root formula. We use these identities and the compatibility of entrywise norms with Schur complements to obtain formulas on $p$-centers for the baby comultiplications of \cite{BK}. Proposition~\ref{prop:babyE} and Theorem~\ref{thm:baby} record the resulting formulas. The parabolic generators and their centrality for $p>2$ are due to Chang and Hu \cite{CH}. Here the emphasis is on exact Artin--Schreier coefficients and functoriality, with an argument also valid for adjacent blocks in characteristic two. Recent shuffle realizations and related $p$-center results for modular Yangians in characteristic $p>3$ appear in \cite{CHH}.

Let $W_e=U(\gl_N,e)$ be the modular finite $W$-algebra for a pyramid of arbitrary shape, $\phi:Y_{n,l}(\sigma)\to W_e$ the modular Brundan--Kleshchev isomorphism \cite[Theorem 4.3]{GTmin} (with the truncation defined in Sect.~\ref{sec:shifted}), and $A_e^{\mathrm{nat}}$ its natural $p$-center. The principal comparison theorem of Part II is Theorem~\ref{thm:general-compare}:
\[
 \phi(Z_p(Y_{n,l}(\sigma)))=A_e^{\mathrm{nat}}.
\]
The argument uses the Miura reflection theorem (Theorem~\ref{thm:reflection}), which detects membership in the natural $p$-center by membership of the Miura image in the Levi $p$-center. Its key geometric input is generic \'etaleness of the classical Miura map. This is the comparison asked for in \cite[Introduction]{GT}. The integral compatibility steps are stated separately in Lemma~\ref{lem:integral-parabolic}, Corollary~\ref{cor:integral-baby} and Lemma~\ref{lem:integral-miura}. In particular the argument does not use the coincidence of restricted quotients as a substitute for equality of the subalgebras.

For a one-sided shift $\sigma_{ij}=\mu_j-\mu_i$ if $i<j$, and zero otherwise, with $\mu_1\leq\cdots\leq\mu_n$, let
\[
 H_\mu=\cG\cap z^\mu GL_n(\kk[z])z^{-\mu},\qquad
 \mathcal W_\mu=\cG/H_\mu.
\]
We prove that $H_\mu$ is coisotropic and identify the shifted $p$-center with the Poisson coordinate algebra of $\mathcal W_\mu^{(1)}$. 
Here and throughout, $X^{(1)}$ denotes the Frobenius twist
of a $\kk$-scheme $X$, namely
\[
X^{(1)}
=
X\times_{\Spec\kk,F_{\kk}}\Spec\kk,
\]
where $F_{\kk}$ is the Frobenius automorphism of $\kk$.

A general shift is handled by an integral shift-change isomorphism. The finite-level $p$-center is the quotient by the Poisson ideal generated by the high coefficients of the first diagonal norm series (Theorem~\ref{thm:truncgeo}); this is the modular counterpart of the characteristic-zero semiclassical truncation of \cite[Proposition 4.7]{Top23}. In conjunction with the comparison theorem, this yields the following sequence of Poisson realizations:
\begin{align*}
 Z_p(Y_n)&\cong\cO(\cG^{(1)}),\\
 Z_p(Y_n(\sigma))&\cong\cO(\mathcal W_\mu^{(1)}),\\
 Z_p(Y_{n,l}(\sigma))&\cong\cO(\mathcal S_e^{(1)}),
\end{align*}
where $\mathcal S_e$ is the good transverse slice with its reduced Lie--Poisson structure, and every bracket uses the negative sign fixed above. In the last isomorphism we use Theorems~\ref{thm:Wnatural} and \ref{thm:general-compare}. The resulting finite-dimensional scheme has varying characteristic polynomial. This distinction matters when comparing with the fixed-parameter slices and their quantum counterparts in \cite{KWWY,BFN,WWY}.

\subsection{Poisson geometry and modular representations}
We return to the finite-level matrix polynomials of Part I. For $P=P_m(z)$ with Smith invariant factors $q_1\mid\cdots\mid q_n$, we prove (Theorem~\ref{thm:smith}) that
\[
 \operatorname{rank}\pi_P=mn^2-\sum_{i,j=1}^n\deg\gcd(q_i,q_j).
\]
Every nonempty fixed-Smith-normal-form stratum is smooth, irreducible and symplectic of this dimension. The maximal rank is attained precisely when the module $\kk[z]^n/P\kk[z]^n$ is cyclic. The characteristic-zero dimension formula is already contained in \cite[Corollary 3.5]{Sh}, with invariant factors in reverse order. Here we establish the rank and smooth algebraic symplectic strata in every prime characteristic using the endomorphisms of the presented module.

Write $D=\dim\mathfrak g^e$. For a simple $W_e$-module with ordinary $p$-character $\eta$ on the slice (and natural $p$-central character $\bar\eta=\eta^{(1)}$), the reduced Skryabin equivalence and the Kac--Weisfeiler theorem give
\[
 p^{(D-\dim\mathfrak g^\eta)/2}\mid\dim V,\qquad
 \dim V\leq p^{(D-N)/2}.
\]
The exponent in the divisibility assertion is half the Poisson rank at $\bar\eta$ on the twisted transverse slice. In rectangular type the comparison with Smith invariant factors gives the more explicit formula
\[
 p^{mn(n-1)/2-\sum_{i=1}^{n-1}(n-i)\deg q_i}\mid\dim V.
\]
The full center in rectangular type admits an Artin--Schreier fiber-product presentation; the general fiber-product and maximal simple-module locus theorems are now available from Shu and Zeng \cite{SZ26} under the standard reductive-group hypotheses. Together with the Azumaya-locus argument of \cite{SZ}, these identify the Azumaya and smooth loci. We use these results as inputs. We compute the images of both differentials in the fiber product in every prime characteristic and express the resulting smoothness criterion in rectangular Yangian coordinates. At a full central character $(\bar\eta,Q)$ with $D_{\bar\eta}(z)=\det(zI_N+\bar\eta)$ and $a_N(Q)=D_{\bar\eta}$, let $m_{\bar\eta}$ be the minimal polynomial of $-\bar\eta$. For each Artin--Schreier image $\beta$ of a root of $Q$, let $M_\beta$ be its total multiplicity in $D_{\bar\eta}$ and $R_\beta$ the largest multiplicity of a single root of $Q$ above it. Set $h_Q=\prod_\beta(z-\beta)^{M_\beta-R_\beta}$. The smoothness criterion of Theorem~\ref{thm:explicit-smooth} is
\[
 \gcd(D_{\bar\eta}/m_{\bar\eta},h_Q)=1.
\]
By the Azumaya--smooth locus identification, this characterizes Azumaya points for $GL_N$. In rectangular coordinates, the criterion reads $\gcd(q_1\cdots q_{n-1},h_Q)=1$. Thus it distinguishes central characters over the same $p$-character, and yields a formula counting the Azumaya characters in each fiber.

\subsection{Organization}
The paper is divided into three parts. Part I (Sects.~\ref{sec:prelim}--\ref{sec:finite}) develops the Poisson--Lie structure, the determinant identity, and the infinite- and finite-level Casimirs. Part II (Sects.~\ref{sec:shifted}--\ref{sec:shiftgeo}) establishes the shifted intersection theorem, the norm and baby comultiplication identities, the Miura comparison, and the coisotropic and transverse-slice realizations. Part III (Sects.~\ref{sec:smith}--\ref{sec:reps}) treats rank strata, Kac--Weisfeiler divisibility, and the full-center and Azumaya geometry. We close with a rank-two example.

\part{Poisson--Lie structures and Casimirs}

\section{Integral forms and Poisson brackets}\label{sec:prelim}
\subsection{Reduction modulo $p$}
Let $R$ be an associative, torsion-free $\ZZ$-algebra, and let $\overline R=R/pR$. For $a,b\in Z(\overline R)$ and lifts $\widetilde a,\widetilde b\in R$, set
\begin{equation}\label{eq:div}
 \{a,b\}=\frac{[\widetilde a,\widetilde b]}{p}\bmod pR.
\end{equation}
This is the construction of Kac--Radul \cite[Sect.~1, (2)--(7)]{KR}, with the generator $p$ of the ideal $(p)$. We recall its elementary properties, including alternation in characteristic two and the functoriality needed below.
\begin{lemma}\label{lem:general}
Formula \eqref{eq:div} defines a Poisson bracket on $Z(\overline R)$. If $a$ lifts to a central element of $R$, then $a$ is Poisson central. If $f:R\to R'$ is a homomorphism between torsion-free $\ZZ$-algebras and the reductions of $f(\widetilde a)$ and $f(\widetilde b)$ are central in $R'/pR'$, then
\begin{equation}\label{eq:funct}
 \overline f(\{a,b\})=\{\overline f(a),\overline f(b)\}.
\end{equation}
\end{lemma}
\begin{proof}
The commutator in \eqref{eq:div} is divisible by $p$. If the lifts are changed by $px$ and $py$, respectively, the change in the divided commutator is $[x,\widetilde b]+[\widetilde a,y]+p[x,y]$, which vanishes modulo $p$. For $c\in R$, the identity
\[
 \left[\frac{[\widetilde a,\widetilde b]}p,c\right]
 =\left[\widetilde a,\frac{[\widetilde b,c]}p\right]
 -\left[\widetilde b,\frac{[\widetilde a,c]}p\right]
\]
shows that \eqref{eq:div} is central modulo $p$. The Leibniz rule and alternation follow from the corresponding commutator identities (alternation is valid also for $p=2$). The Jacobi identity follows by dividing the Jacobi identity for the lifted elements by $p^2$. The last two assertions follow directly from \eqref{eq:div} and the torsion-freeness of $R'$.
\end{proof}
If $R$ and $R'$ are free over $\ZZ$, the bracket on the subalgebra $Z(\overline R)\otimes Z(\overline R')$ of the center of $(R\otimes R')/p(R\otimes R')$ is the tensor product Poisson bracket: brackets of elements from distinct factors are zero. Polynomial parameters in an integral lift are Poisson central. These two observations will be used for iterated evaluation homomorphisms.

For an $\FF_p$-algebra $A$ and a field extension $\kk/\FF_p$, one has $Z(A\otimes_{\FF_p}\kk)=Z(A)\otimes_{\FF_p}\kk$. Indeed, write any element as a finite sum with linearly independent scalar coefficients in $\kk$; centrality is equivalent to centrality of the corresponding coefficients in $A$. Thus we may extend \eqref{eq:div} by $\kk$-bilinearity. This avoids any choice of lifts of elements of $\kk$ to characteristic zero.

\subsection{The integral Yangian}
The integral RTT Yangian $Y_{n,\ZZ}$ is generated by $T_{ij}^{(r)}$, $1\leq i,j\leq n$, $r>0$, with defining relations
\begin{equation}\label{eq:rttcoef}
 [T_{ij}^{(r+1)},T_{kl}^{(s)}]-[T_{ij}^{(r)},T_{kl}^{(s+1)}]
 =T_{kj}^{(r)}T_{il}^{(s)}-T_{kj}^{(s)}T_{il}^{(r)}
\end{equation}
for $r,s\geq 0$, where $T_{ij}^{(0)}=\delta_{ij}$. Equivalently,
\begin{equation}\label{eq:rtt}
 (u-v)[T_{ij}(u),T_{kl}(v)]
 =T_{kj}(u)T_{il}(v)-T_{kj}(v)T_{il}(u).
\end{equation}
The loop filtration $F_\bullet$ is defined by $\deg T_{ij}^{(r)}=r-1$. In characteristic zero and in characteristic $p$ the PBW theorem identifies the associated graded algebra with $U(\gl_n[t])$; see \cite[Theorem 4.1]{BT} for the modular statement. The same PBW basis works integrally. For completeness, successive use of \eqref{eq:rttcoef} gives
\[
 [T_{ij}^{(r)},T_{kl}^{(s)}]=\sum_{a=0}^{\min(r,s)-1}
 (T_{kj}^{(a)}T_{il}^{(r+s-1-a)}-T_{kj}^{(r+s-1-a)}T_{il}^{(a)}).
\]
With the auxiliary filtration $\deg T_{ij}^{(r)}=r$, all terms of the commutator have strictly smaller degree than $r+s$. Thus ordered monomials span over $\ZZ$ by straightening. Their linear independence follows from the characteristic zero PBW theorem. In particular $Y_{n,\ZZ}$ is free over $\ZZ$, its reduction is the RTT Yangian over $\FF_p$, and its scalar extension is $Y_n$. The loop filtration is spanned in each degree by the corresponding ordered PBW monomials; the commutator formula preserves this filtration. The leading symbols satisfy the current Lie algebra relations and the same PBW basis proves
\begin{equation}\label{eq:grY}
 \gr Y_n\cong U(\gl_n[t]),\qquad \gr_{r-1}T_{ij}^{(r)}\mapsto e_{ij}t^{r-1}.
\end{equation}
We equip $Z(Y_n)$ with the bracket of Lemma \ref{lem:general} for $Y_{n,\ZZ}$, extended to $\kk$. The Hopf structure of the RTT Yangian is defined over $\ZZ$, with
\begin{equation}\label{eq:copT}
 \Delta(T_{ij}(u))=\sum_a T_{ia}(u)\otimes T_{aj}(u),\qquad
 \varepsilon(T_{ij}(u))=\delta_{ij},\qquad \mathcal A(T(u))=T(u)^{-1}.
\end{equation}

\subsection{The center of the modular Yangian}
The quantum determinant is the series
\begin{equation}\label{eq:qdet}
 C(u)=\sum_{\sigma\in S_n}\operatorname{sgn}(\sigma)
 T_{\sigma(1),1}(u)\cdots T_{\sigma(n),n}(u-n+1)
 =1+\sum_{r>0}C^{(r)}u^{-r}.
\end{equation}
Its coefficients generate $Z_{\HC}(Y_n)$ and are central in the integral Yangian, since they are central over $\mathbb Q$ and the integral form is torsion-free. Consequently Lemma \ref{lem:general} gives
\begin{equation}\label{eq:HCzero}
 \{Z_{\HC}(Y_n),Z(Y_n)\}=0.
\end{equation}
The quantum determinant is group-like: $\Delta(C(u))=C(u)\otimes C(u)$. This standard RTT identity holds integrally by the characteristic zero identity and the freeness just proved.

We recall the following facts from \cite[Theorems 5.11, 6.9]{BT}. Write
\[
 S_{ij}(u)=\sum_{r\geq0}S_{ij}^{(r)}u^{-r},\qquad BC(u)=\sum_{r\geq0}BC^{(r)}u^{-r}.
\]
Then
\begin{align}
 Z(Y_n)&=Z_{\HC}(Y_n)Z_p(Y_n),\label{eq:centergen}\\
 Z_{\HC}(Y_n)&=\kk[C^{(r)}\mid r>0],\label{eq:HCgen}\\
 Z_p(Y_n)&=\kk[S_{ij}^{(pr)}\mid 1\leq i,j\leq n,\ r>0],\label{eq:pgen}\\
 Z_{\HC}(Y_n)\cap Z_p(Y_n)&=\kk[BC^{(pr)}\mid r>0].\label{eq:intersection}
\end{align}
Each of the last three displayed algebras is freely generated by its indicated generators. In addition, $S_{ij}^{(pr)}\in F_{p(r-1)}Y_n$ and
\begin{equation}\label{eq:BTsymbol}
 \gr_{p(r-1)} S_{ij}^{(pr)}=(e_{ij}t^{r-1})^p-\delta_{ij}e_{ij}t^{p(r-1)}.
\end{equation}
We will use \eqref{eq:centergen} and \eqref{eq:HCzero} to reduce the computation of the Poisson bracket on $Z(Y_n)$ to the computation on $Z_p(Y_n)$.

\subsection{The Kac--Radul bracket}
For a restricted Lie algebra $\mathfrak g$, let $\xi(x)=x^p-x^{[p]}$ for $x\in\mathfrak g$, and let $Z_p(U(\mathfrak g))$ be the subalgebra generated by these elements. The map $\xi$ is additive and $p$-semilinear. For $\mathfrak g=\gl_n$, the restricted operation is matrix $p$-th power. We spell out the normalization in the original source. Kac--Radul \cite[Sect.~3, pp.~81--83]{KR} use the divided commutator with denominator $p!$, interpreted over $\ZZ_{(p)}$ (where $(p!)=(p)$). Their Theorem~1, equation (20), allows a correction term in the Lie center for a general integral Lie algebra with restricted reduction. For the Lie algebra of an affine algebraic group defined over $\ZZ$, their Corollary~1 removes this term for the canonical restricted structure. In their normalization the bracket of $\xi(x)$ and $\xi(y)$ is $\xi([x,y])$. Since
\[
 \frac{[\widetilde a,\widetilde b]}p
 =(p-1)!\frac{[\widetilde a,\widetilde b]}{p!},\qquad (p-1)!\equiv-1\pmod p,
\]
our convention \eqref{eq:div} gives the formula (also recorded in \cite[Lemma 2.1]{T})
\begin{equation}\label{eq:KR}
 \{\xi(x),\xi(y)\}=-\xi([x,y]),
\end{equation}
where the bracket is obtained from $U(\gl_n(\ZZ))$ as in \eqref{eq:div}. In particular, for $X_{ij}=\xi(e_{ij})=e_{ij}^p-\delta_{ij}e_{ij}$,
\begin{equation}\label{eq:KRmatrix}
 \{X_{ij},X_{kl}\}=\delta_{il}X_{kj}-\delta_{jk}X_{il}.
\end{equation}
For completeness, no restriction on $n$ is needed in applying the corollary: one can embed $GL_n$ over $\ZZ$ into $SL_d$ via $g\mapsto\operatorname{diag}(g,\det(g)^{-1},I_{d-n-1})$, choosing $d\geq n+1$ with $p\nmid d$. The Lie map is integral and its reduction is an injective restricted map. PBW gives an injective map of modular enveloping algebras, and the images of the $p$-central elements are central in the target. Theorem~1 of \cite{KR} for $\mathfrak{sl}_d$ has zero correction term, since its Lie center is zero. Functoriality then gives the stated formula also when $p\mid n$. Its analogue for the polynomial current Lie algebra is established in Sect.~\ref{sec:geom} by evaluation, not by assuming the correction term of the general Kac--Radul theorem vanishes for arbitrary restricted Lie algebras.

\section{The Artin--Schreier parameter and the coproduct}\label{sec:coproduct}
\subsection{A system of generators of the $p$-center}
We first justify \eqref{eq:AS}. Let $A$ be a commutative $\kk$-algebra. The invariants in $A[[u^{-1}]]$ under the translation $u\mapsto u+1$ are precisely $A[[(u^p-u)^{-1}]]$. In fact, if a nonconstant invariant series, after subtracting its constant term, has leading term $a_m u^{-m}$, the coefficient of $u^{-m-1}$ in the difference of its translate and itself is $-ma_m$. Since every nonzero element of $\FF_p$ is invertible in $A$, one has $p\mid m$. Subtracting $a_m(u^p-u)^{-m/p}$ increases the order at infinity. Iteration, in the $u^{-1}$-adic topology, proves the assertion and uniqueness follows from the orders of the powers of $(u^p-u)^{-1}$.

The RTT relations show that the coefficients of each fixed entry $T_{ij}(u)$ commute. In characteristic $p$, translating $S_{ij}(u)$ by $1$ cyclically permutes its factors. Applying the invariant-series assertion with $A=Z_p(Y_n)$ gives \eqref{eq:AS}. Since
\[
 (u^p-u)^{-q}=u^{-pq}(1-u^{-(p-1)})^{-q},
\]
comparison of the coefficients of $u^{-pr}$ yields
\begin{equation}\label{eq:triangular}
 S_{ij}^{(pr)}=s_{ij}^{(r)}+\sum_{q<r}c_{rq}s_{ij}^{(q)},\qquad c_{rq}\in\FF_p,
\end{equation}
where $c_{rq}=\binom{q+p\ell-1}{p\ell}$ if $r-q=(p-1)\ell$ with $\ell>0$, and zero otherwise. The change of generators is unitriangular. Thus \eqref{eq:pgen} and \eqref{eq:BTsymbol} imply
\begin{equation}\label{eq:sgen}
 Z_p(Y_n)=\kk[s_{ij}^{(r)}\mid 1\leq i,j\leq n,\ r>0]
\end{equation}
freely, and $s_{ij}^{(r)}\in F_{p(r-1)}Y_n$ with the same leading symbol as in \eqref{eq:BTsymbol}.

\subsection{The coproduct of the $p$-central series}
The coproduct formula for $n=2$ is due to Chang, J.~Hu and Topley \cite[Corollary 2.6]{CHT}; their Theorem 2.8 gives the restricted Hopf quotient in rank two. The following argument extends the formula to all $n$ by grouping the terms by multiplicity. It is the key to the use of iterated evaluations.
\begin{proposition}\label{prop:cop}
The $p$-center is a Hopf subalgebra of $Y_n$ and
\begin{equation}\label{eq:copS}
 \Delta(S_{ij}(u))=\sum_{a=1}^n S_{ia}(u)\otimes S_{aj}(u).
\end{equation}
\end{proposition}
\begin{proof}
Substitution of $v=u-1$ in \eqref{eq:rtt}, for entries of the same column or row respectively, gives
\begin{align}
 T_{aj}(u)T_{bj}(u-1)&=T_{bj}(u)T_{aj}(u-1),\label{eq:col}\\
 T_{ia}(u-1)T_{ib}(u)&=T_{ib}(u-1)T_{ia}(u).\label{eq:row}
\end{align}
These substitutions in the cleared RTT relation are valid in $Y_n[[u^{-1}]]$, since each coefficient after substitution is a finite sum. By \eqref{eq:copT},
\begin{equation}\label{eq:copExpand}
 \Delta(S_{ij}(u))=\sum_{a_0,\ldots,a_{p-1}=1}^n
 \left(\prod_{r=0}^{p-1}T_{ia_r}(u-r)\right)\otimes
 \left(\prod_{r=0}^{p-1}T_{a_rj}(u-r)\right),
\end{equation}
where each product is written in increasing order of $r$. By \eqref{eq:col}, the second factor depends only on the multiplicities of the indices in the tuple $(a_0,\ldots,a_{p-1})$.

To sum the first factors for a given multiplicity vector $(m_1,\ldots,m_n)$, introduce commuting indeterminates $x_1,\ldots,x_n$ and set $A(u)=\sum_a x_a T_{ia}(u)$. The RTT relation gives $(u-v-1)[A(u),A(v)]=0$. Multiplication by $u-v-1$ is injective: in the iterated Laurent series ring in $u^{-1}$ over the Laurent series ring in $v^{-1}$, its leading coefficient in $u$ is $1$. Hence $[A(u),A(v)]=0$. In particular we have
\[
 \prod_{r=0}^{p-1} A(u-r)=A(u-p+1)\cdots A(u-1)A(u).
\]
The required sum of first factors is the coefficient of $x_1^{m_1}\cdots x_n^{m_n}$ in this product. In the reversed product all terms with these multiplicities coincide by \eqref{eq:row}. Their sum is therefore a multiple of the multinomial coefficient $\binom{p}{m_1,\ldots,m_n}$. This coefficient vanishes in $\kk$ unless one of the $m_a$ is $p$. Only the constant tuples contribute to \eqref{eq:copExpand}, giving \eqref{eq:copS}.

The counit sends $\cS(z)$ to $I_n$. By the antipode identity, \eqref{eq:copS} gives $\mathcal A(\cS(z))=\cS(z)^{-1}$. The coefficients of the inverse belong to the $p$-center. This proves the Hopf assertion.
\end{proof}

\section{Computation of the Poisson bracket}\label{sec:proof}
\subsection{Evaluation homomorphisms}
For a central indeterminate $a$ there is an integral homomorphism
\begin{equation}\label{eq:eval}
 \ev_a:Y_{n,\ZZ}\longrightarrow U(\gl_n(\ZZ))[a],\qquad
 T_{ij}(u)\mapsto\delta_{ij}+\frac{e_{ij}}{u-a}.
\end{equation}
It follows directly from the defining RTT relations. We use the same notation for its reduction and scalar extension. Put $b=a^p-a$. In characteristic $p$ the identity $\prod_{r\in\FF_p}(v-r)=v^p-v$ gives, for $i\ne j$,
\[
 \ev_a(S_{ij}(u))=\frac{e_{ij}^p}{(u-a)^p-(u-a)}.
\]
For $i=j$, the numerator in the product is $(u-a+e_{ii})^p-(u-a+e_{ii})$ and the denominator is the same as above. Thus in both cases
\begin{equation}\label{eq:evalS}
 \ev_a(\cS_{ij}(z))=\delta_{ij}+\frac{X_{ij}}{z-b},
 \qquad X_{ij}=e_{ij}^p-\delta_{ij}e_{ij}.
\end{equation}
In particular the image of the $p$-center is contained in $Z_p(U(\gl_n))[a]$. It is important that the images are central in the whole target of \eqref{eq:eval}, since general homomorphisms of algebras need not preserve centers.

For $m>0$, introduce independent indeterminates $a_1,\ldots,a_m$ and set
\begin{equation}\label{eq:Phi}
 \Phi_m=(\ev_{a_1}\otimes\cdots\otimes\ev_{a_m})\circ\Delta^{(m-1)}:
 Y_n\longrightarrow U(\gl_n)^{\otimes m}[a_1,\ldots,a_m].
\end{equation}
For the corresponding matrices $E^{[q]}=(e_{ij}^{[q]})$ and $X^{[q]}=(X_{ij}^{[q]})$ in the $q$th tensor factor, and $b_q=a_q^p-a_q$, one has
\begin{align}
 \Phi_m(T(u))&=\prod_{q=1}^m\left(I_n+\frac{E^{[q]}}{u-a_q}\right),\label{eq:evalTmulti}\\
 \Phi_m(\cS(z))&=\prod_{q=1}^m\left(I_n+\frac{X^{[q]}}{z-b_q}\right).\label{eq:evalSmulti}
\end{align}
The first equality follows from \eqref{eq:copT}; the second follows from Proposition \ref{prop:cop} and \eqref{eq:evalS}. All maps in \eqref{eq:Phi} lift integrally. In particular, by Lemma \ref{lem:general}, the bracket of any two coefficients of $\cS(z)$ is carried to the bracket of their images in the tensor product of the enveloping algebras.

\subsection{Separation of elements by iterated evaluations}
\begin{lemma}\label{lem:separate}
One has $\bigcap_{m>0}\ker\Phi_m=0$.
\end{lemma}
\begin{proof}
Equip $Y_n$ with the loop filtration and the target of \eqref{eq:Phi} with the filtration by total degree in the parameters $a_q$ (all $e_{ij}^{[q]}$ have degree zero). The coefficient of $u^{-r}$ in \eqref{eq:evalTmulti} has parameter degree at most $r-1$. The terms containing a single $E^{[q]}$ give precisely its component of degree $r-1$; those containing two or more such factors have parameter degree at most $r-2$. Hence $\Phi_m$ is filtered and its associated graded homomorphism, under \eqref{eq:grY}, is given by
\begin{equation}\label{eq:evcurrent}
 e_{ij}t^r\mapsto\sum_{q=1}^m a_q^r e_{ij}^{[q]},\qquad r\geq0.
\end{equation}
Let $0\ne y\in Y_n$ and let $\overline y$ be its nonzero leading loop symbol. Take the PBW symbol of $\overline y$ in the symmetric algebra $S(\gl_n[t])$, and choose $N$ so that this symbol belongs to the polynomial algebra in the variables $e_{ij}t^r$ with $0\leq r\leq N$. Over $K=\kk(a_1,\ldots,a_m)$, the linear map induced by \eqref{eq:evcurrent} is injective on their span for $m\geq N+1$. Indeed, the relevant matrix is a Vandermonde matrix, separately for each pair $i,j$. The induced map on symmetric algebras is injective on the polynomial algebra in those variables. Thus the PBW symbol of the image of $\overline y$ is nonzero. This implies $\Phi_m(y)\ne0$ and proves the lemma.
\end{proof}

\subsection{The quadratic bracket}
We first compute the bracket of a single evaluation matrix. Let $L(z)=I_n+X/(z-b)$, with $X=(X_{ij})$. By \eqref{eq:KRmatrix},
\begin{align*}
 (z-w)\{L_{ij}(z),L_{kl}(w)\}
 &=\frac{(z-w)(\delta_{il}X_{kj}-\delta_{jk}X_{il})}{(z-b)(w-b)}\\
 &=L_{kj}(w)L_{il}(z)-L_{kj}(z)L_{il}(w).
\end{align*}
Here the terms quadratic in $X$ cancel because its entries commute.

\begin{lemma}\label{lem:mult}
Suppose that $A(z)$ and $B(z)$ are matrices over a commutative Poisson algebra (with coefficients in the formal series in $z^{-1}$), each satisfying \eqref{eq:rmatintro}. If all coefficients of $A(z)$ Poisson commute with all coefficients of $B(z)$, then $A(z)B(z)$ also satisfies \eqref{eq:rmatintro}.
\end{lemma}
\begin{proof}
Set $M=AB$ and use tensor-leg notation, suppressing the spectral parameters. The Leibniz rule and the mutual Poisson commutativity give
\begin{align*}
 (z-w)\{M_1,M_2\}
 &=(z-w)\{A_1,A_2\}B_1B_2+(z-w)A_1A_2\{B_1,B_2\}\\
 &=-[P,A_1A_2]B_1B_2-A_1A_2[P,B_1B_2]\\
 &=-[P,M_1M_2].
\end{align*}
The equality $A_1A_2B_1B_2=M_1M_2$ uses commutativity of the coefficient algebra. This proves the assertion.
\end{proof}

\begin{proof}[Proof of Theorem \ref{thm:main}(2)]
Each factor on the right hand side of \eqref{eq:evalSmulti} satisfies \eqref{eq:rmatintro} by the single evaluation computation. The entries of factors belonging to distinct tensor components Poisson commute. By Lemma \ref{lem:mult}, the product satisfies the same identity. Since the $\Phi_m$ lift integrally and the images of the $p$-center are central, Lemma \ref{lem:general} shows that the image under every $\Phi_m$ of
\begin{align*}
 &(z-w)\{\cS_{ij}(z),\cS_{kl}(w)\}\\
 &\hspace{15mm}-\cS_{kj}(w)\cS_{il}(z)+\cS_{kj}(z)\cS_{il}(w)
\end{align*}
is zero. Applying Lemma \ref{lem:separate} to each coefficient proves \eqref{eq:main}.

For clarity, this identity determines the bracket coefficient by coefficient. Put $s_{ij}^{(0)}=\delta_{ij}$. Comparison of coefficients of $z^{-r}w^{-s}$ gives
\begin{align*}
 \{s_{ij}^{(r+1)},s_{kl}^{(s)}\}-\{s_{ij}^{(r)},s_{kl}^{(s+1)}\}
 &=s_{kj}^{(s)}s_{il}^{(r)}-s_{kj}^{(r)}s_{il}^{(s)}.
\end{align*}
Since brackets involving $s_{ij}^{(0)}$ vanish, iteration yields, for $r,s>0$,
\begin{equation}\label{eq:coeffbracket}
 \begin{split}
 \{s_{ij}^{(r)},s_{kl}^{(s)}\}=\sum_{a=0}^{\min(r,s)-1}
 \big(&s_{kj}^{(r+s-1-a)}s_{il}^{(a)}\\[-3pt]
 &-s_{kj}^{(a)}s_{il}^{(r+s-1-a)}\big).
 \end{split}
\end{equation}
In reducing the sum to $\min(r,s)$ terms, the extra terms cancel in pairs by interchanging $a$ and $r+s-1-a$. In particular $Z_p(Y_n)$ is Poisson closed. The coproduct is \eqref{eq:copS}, and Lemma \ref{lem:general} applied to the integral coproduct shows that it is Poisson on $Z_p(Y_n)$ with the tensor product bracket. The counit is Poisson and the antipode is anti-Poisson, either by the corresponding integral maps or by the Hopf identities. Since $Z_{\HC}(Y_n)$ is generated by the coefficients of a central group-like series, it too is a Hopf subalgebra. By \eqref{eq:centergen} the full center is therefore a Hopf subalgebra, and the same functoriality of the bracket makes it a Poisson Hopf algebra. This finishes the proof.
\end{proof}

The bracket can also be expressed in the original spectral variables without introducing the new coefficients:
\begin{equation}\label{eq:originalbracket}
 \begin{split}
 ((u-v)^p-(u-v))\{S_{ij}(u),S_{kl}(v)\}
 ={}&S_{kj}(v)S_{il}(u)\\&-S_{kj}(u)S_{il}(v).
 \end{split}
\end{equation}
The equalities \eqref{eq:HCzero}, \eqref{eq:centergen}, and \eqref{eq:coeffbracket} determine the bracket on the full center. In particular, the construction computes the lower loop-degree terms as well as the leading term of the bracket.

\section{The current algebra and the Poisson--Lie group}\label{sec:geom}
\subsection{The loop filtration}
For $r\geq0$ define
\[
 \xi_{ij}^{(r)}=(e_{ij}t^r)^p-\delta_{ij}e_{ij}t^{pr}\in Z_p(U(\gl_n[t])).
\]
The integral enveloping algebra $U(\gl_n(\ZZ)[t])$ is free over $\ZZ$ by PBW and provides the divided-commutator bracket on the center of $U(\gl_n[t])$. To verify the Kac--Radul formula for this infinite-dimensional restricted Lie algebra, consider the homomorphisms of enveloping algebras induced by the integral evaluation maps \eqref{eq:evcurrent}. Their reductions carry $\xi_{ij}^{(r)}$ to $\sum_q a_q^{pr}X_{ij}^{[q]}$ by $p$-semilinearity of the $p$-center map. These elements are central in the target and all polynomial parameters are Poisson central. It follows from \eqref{eq:KRmatrix} that the images satisfy
\begin{equation}\label{eq:current}
 \{\xi_{ij}^{(r)},\xi_{kl}^{(s)}\}=\delta_{il}\xi_{kj}^{(r+s)}-\delta_{jk}\xi_{il}^{(r+s)}.
\end{equation}
The same Vandermonde argument as in Lemma \ref{lem:separate}, now applied directly to the PBW symbols of elements of $U(\gl_n[t])$, shows that this family of evaluations separates elements. Thus \eqref{eq:current} holds in the current enveloping algebra. In particular its $p$-center is Poisson closed. Additivity and $p$-semilinearity of $\xi$ imply the general form \eqref{eq:KR} for $\gl_n[t]$.

\begin{proof}[Proof of Theorem \ref{thm:main}(3)]
By \eqref{eq:BTsymbol} and \eqref{eq:triangular}, $s_{ij}^{(r)}$ has loop degree $p(r-1)$ and leading symbol $\xi_{ij}^{(r-1)}$. These symbols are algebraically independent by the restricted PBW theorem. Thus the filtration on $Z_p(Y_n)$ is the polynomial filtration with these generator degrees, including degree zero for the first-level generators. In \eqref{eq:coeffbracket}, the summand for $a=0$ is
\[
 \delta_{il}s_{kj}^{(r+s-1)}-\delta_{kj}s_{il}^{(r+s-1)}
\]
and has degree at most $p(r+s-2)$. Every summand for $a>0$ has degree at most $p(r+s-3)$. The Leibniz rule shows that the bracket is filtered of degree zero. On passing to the associated graded algebra, the $a>0$ summands disappear, and the resulting bracket on the leading symbols is \eqref{eq:current}. This proves the asserted isomorphism of Poisson algebras.
\end{proof}

The bracket on the entire center is also filtered of degree zero: every central element of loop degree at most $d$ over $\FF_p$ has a lift of degree at most $d$ by the integral PBW basis. Dividing the commutator of such lifts by $p$ does not increase its loop degree, since each filtered piece is $p$-saturated. However, the result of Theorem \ref{thm:main}(3) on the $p$-center is more precise: it identifies the filtered deformation explicitly. Under $Z_p(U(\gl_n[t]))\cong S(\gl_n[t]^{(1)})$, where the superscript denotes the Frobenius twist, \eqref{eq:current} is the negative Lie--Poisson bracket.

\subsection{The Poisson--Lie group associated to the $p$-center}
Let $\cG$ be the group scheme introduced in Sect.~1.2. If $L_{ij}(z)=\delta_{ij}+\sum_{r>0}l_{ij}^{(r)}z^{-r}$, then
\[
 \cO(\cG)=\kk[l_{ij}^{(r)}\mid 1\leq i,j\leq n,\ r>0],\qquad
 \Delta(L_{ij}(z))=\sum_a L_{ia}(z)\otimes L_{aj}(z).
\]
The algebra is a polynomial algebra in countably many generators; no finite-type assumption is made. Equip it with the negative rational $r$-matrix bracket \eqref{eq:rmatintro}, interpreted coefficientwise as in \eqref{eq:coeffbracket}. The coordinate functions $l_{ij}^{(r)}$ are freely identified with the generators $s_{ij}^{(r)}$, so Theorem \ref{thm:main} also verifies the Jacobi identity for this bracket in all characteristics under consideration.
\begin{corollary}\label{cor:PL}
The homomorphism $\cO(\cG)\to Z_p(Y_n)$, $l_{ij}^{(r)}\mapsto s_{ij}^{(r)}$, is an isomorphism of Poisson Hopf algebras. The reduction modulo $p$ bracket on the $p$-center corresponds to the negative of the usual rational RTT Poisson bracket on $\cG$.
\end{corollary}

\begin{proof}
The algebra assertion is \eqref{eq:sgen}. The Hopf and Poisson assertions are \eqref{eq:mainco} and \eqref{eq:main}. In tensor-leg notation, the $(ik,jl)$ entry of $[P,\cS_1(z)\cS_2(w)]$ is $\cS_{kj}(z)\cS_{il}(w)-\cS_{il}(z)\cS_{kj}(w)$, giving precisely the sign in \eqref{eq:rmatintro}.
\end{proof}
\subsection*{The Frobenius map in the Rees algebra}
The canonical filtration $K_\bullet$ defined by $\deg_K T_{ij}^{(r)}=r$ has commutative associated graded algebra $C=\cO(\cG)$ by PBW; write $x_{ij}^{(r)}$ for the corresponding symbol. Its semiclassical bracket is the usual (positive-sign) rational RTT bracket. This filtration is different from the loop filtration used above. Write $\mathcal R_K(Y_n)=\bigoplus_{d\geq0}K_dY_n\hbar^d\subseteq Y_n[\hbar]$ for the Rees algebra. It is torsion-free, hence flat, over $\kk[\hbar]$. Set
\[
 \widehat s_{ij}^{(r)}=\hbar^{pr}s_{ij}^{(r)},\qquad \widehat s_{ij}^{(0)}=\delta_{ij}.
\]
The element $s_{ij}^{(r)}$ lies in $K_{pr}Y_n$ and has symbol $(x_{ij}^{(r)})^p$. Indeed, the component of canonical degree $pr$ in the coefficient of $u^{-pr}$ of the norm comes from taking all factors without spectral shifts. In the commutative associated graded, the corresponding product is the $p$th power of the series $X_{ij}(u)$ of RTT symbols, whose coefficient of $u^{-pr}$ is $(x_{ij}^{(r)})^p$. Terms introduced by translating $u$ have smaller canonical degree. The triangular Artin--Schreier change \eqref{eq:triangular} adds only lower-degree coefficients. Thus the map
\[
 C^{(1)}\longrightarrow Z(\mathcal R_K(Y_n)),\qquad
 (x_{ij}^{(r)})^{(1)}\longmapsto\widehat s_{ij}^{(r)}
\]
is an algebra homomorphism lifting relative Frobenius under specialization at $\hbar=0$. It is injective, since its specialization at $\hbar=0$ is the injective Frobenius map on a polynomial algebra over a perfect field. At $\hbar=1$ its image is exactly $Z_p(Y_n)$. This gives a Frobenius-constant structure in the sense of \cite{BezKal,Lon} for the canonical Rees family in this presentation; the twist of $C$ should not be confused with taking $p$th powers of arbitrary elements of the noncommutative Yangian.

We distinguish two Poisson brackets: the semiclassical
bracket obtained by division by $\hbar$, and the
mixed-characteristic bracket obtained by division by $p$.
For the latter, we work with the canonical integral Rees
algebra, which is torsion-free over $\ZZ$.
By the integral PBW theorem, its reduction modulo $p$,
followed by extension of scalars to $\kk$, is precisely
$\mathcal R_K(Y_n)$. The inclusion in $Y_{n,\ZZ}[\hbar]$ and Lemma~\ref{lem:general} apply to the homogenized central generators. Since $a+(r+s-1-a)=r+s-1$, \eqref{eq:coeffbracket} gives
\[
 \begin{split}
 \{\widehat s_{ij}^{(r)},\widehat s_{kl}^{(s)}\}_{p}
 =\hbar^p\sum_{a=0}^{\min(r,s)-1}
 \big(&\widehat s_{kj}^{(r+s-1-a)}\widehat s_{il}^{(a)}\\
 &-\widehat s_{kj}^{(a)}\widehat s_{il}^{(r+s-1-a)}\big).
 \end{split}
\]
Here $\hbar$ is Poisson central. The generators $\widehat s_{ij}^{(r)}$ are algebraically independent over $\kk[\hbar]$ (invert $\hbar$ and use the independence of the $s_{ij}^{(r)}$). On the polynomial subalgebra they generate together with $\hbar$, the bracket is divisible by $\hbar^p$; division by that central non-zero-divisor defines a Poisson bracket there. Under the Frobenius map just described, it is the negative of the twisted classical RTT bracket, extended $\kk[\hbar]$-bilinearly. The raw bracket specializes to zero at $\hbar=0$; the normalized bracket retains the negative twisted RTT bracket.

\subsection*{Homogeneous norms and evaluation compatibility}
There is an exact homogeneous form of the Artin--Schreier coordinate. Set
\[
 \widehat T_{ij}(u)=\delta_{ij}+\sum_{r>0}\hbar^r T_{ij}^{(r)}u^{-r},
 \qquad Z=u^p-\hbar^{p-1}u.
\]
Then, in the canonical Rees algebra,
\begin{equation}\label{eq:homogeneous-norm}
 \prod_{a\in\FF_p}\widehat T_{ij}(u-a\hbar)
 =\delta_{ij}+\sum_{r>0}\widehat s_{ij}^{(r)}Z^{-r}.
\end{equation}
Indeed after inverting $\hbar$ the identity is precisely the original norm
identity with spectral argument $u/\hbar$, and both sides belong to the
Rees algebra coefficientwise. Here $Z^{-r}$ is expanded at infinity.
For an evaluation parameter write $\widehat a=\hbar a$ and
$\widehat e_{ij}=\hbar e_{ij}$, with the parameter and matrix units of
degree one. The integral evaluation homomorphism is filtered for these
canonical filtrations, and the induced Rees homomorphism sends the
left side of \eqref{eq:homogeneous-norm} to
\begin{equation}\label{eq:homogeneous-evaluation}
 \delta_{ij}+\frac{\widehat X_{ij}}{Z-\widehat b},\qquad
 \widehat X_{ij}=\widehat e_{ij}^p-\delta_{ij}\hbar^{p-1}\widehat e_{ij},
 \quad \widehat b=\widehat a^p-\hbar^{p-1}\widehat a.
\end{equation}
This follows either by the orbit product or by homogenizing
\eqref{eq:evalS}. The coproduct gives the ordered product of these
matrices for iterated evaluations. Thus the lift of relative Frobenius
commutes with the full family of evaluation maps, provided the central
parameters are endowed with the indicated Artin--Schreier lift.
The iterated evaluation homomorphisms $\Phi_m$ of
Lemma~\ref{lem:separate} are filtered and hence induce
homomorphisms between the corresponding Rees algebras,
\[
\widehat{\Phi}_m:
\mathcal R_K(Y_n)\longrightarrow
\mathcal R_F\left(
U(\gl_n)^{\otimes m}[a_1,\ldots,a_m]\right),
\]
where $F$ is the filtration assigning degree one to the
matrix units and the evaluation parameters.
These Rees homomorphisms are jointly injective:
after inverting $\hbar$, this follows from
Lemma~\ref{lem:separate}, and the assertion before
localization follows from the $\hbar$-torsion-freeness
of $\mathcal R_K(Y_n)$.
Consequently, the Frobenius lift is uniquely determined
by its images under the iterated Rees evaluation
homomorphisms. The corresponding lift in the target enveloping algebra
is the Rees homogenization of the usual restricted
$p$-center map $x^{(1)}\mapsto x^p-x^{[p]}$.

\subsection*{Remark on jets}
The finite-dimensional schemes of jets of $\cG$ form an inverse system of group schemes. We use the bracket on the full coordinate algebra of $\cG$; it need not restrict to the coordinate algebras of those jet groups, because the right hand side of \eqref{eq:coeffbracket} can involve higher coefficients.

\section{The determinant and the full center}\label{sec:det}
\subsection{Norms and block Gauss decomposition}
The centrality and algebraic generation results for parabolic coordinates in odd characteristic are established in \cite[Theorems 4.5, 4.9, 4.11 and 4.18]{CH}. Their proof includes the comparison under block refinements. We need the exact series identities with classical Gauss factors, including their validity in characteristic two, rather than just centrality and the leading symbols of generators.

For an RTT matrix $U(u)$ obtained from $T(u)$ by the operations below, let $\mathcal N(U)(z)$ denote its entrywise norm, with spectral coordinate $z=u^p-u$. This notation refers to a norm of entries, not to the product of matrices at shifted arguments. We use the classical block decomposition
\[
 \cS(z)=\mathcal F(z)\mathcal D(z)\mathcal E(z),
\]
where $\mathcal F$ and $\mathcal E$ are lower and upper block unitriangular, and $\mathcal D$ is block diagonal. Write $T=FDE$ for the corresponding quantum Gauss decomposition. All inverses and factorizations are taken in series at infinity.

\begin{lemma}\label{lem:block-norm}
For any composition of $n$, the diagonal blocks and adjacent root blocks satisfy, entrywise,
\begin{align}
 \mathcal D_{a;ij}(u^p-u)&=\prod_{b\in\FF_p}D_{a;ij}(u-b),\label{eq:blockDnorm}\\
 \mathcal E_{a;ij}(u^p-u)&=E_{a;ij}(u)^p,\qquad
 \mathcal F_{a;ji}(u^p-u)=F_{a;ji}(u)^p.\label{eq:blockEnorm}
\end{align}
In particular, the coefficients on the right belong to the unshifted $p$-center in every characteristic.
\end{lemma}
\begin{proof}
For a principal submatrix inclusion $\iota_{I,K}:Y_{|I|}\to Y_{|K|}$ (where $I\subseteq K$), the norm commutes with $\iota_{I,K}$ by its entrywise definition. To handle Schur complements we use the inversion automorphism, rather than the antipode alone. In the notation of \cite[Sect.~2, (A5), and Sect.~4]{BKP}, let
\[
 \omega_d(T(u))=T(-u)^{-1}.
\]
It is an involutive algebra automorphism and is defined integrally: the formulas for its coefficients use only integral series inversion and the characteristic-zero relations descend by integral PBW. Write $\epsilon(T(u))=T(-u)$ for the spectral sign antiautomorphism, so $\omega_d=\mathcal A\circ\epsilon$ (equivalently $\mathcal A=\omega_d\circ\epsilon$). The fixed-entry factors in the norm commute, and $\epsilon$ carries their product to the norm at $-u$, after permuting the residues. Proposition~\ref{prop:cop} and $(-u)^p-(-u)=-z$ therefore give
\begin{equation}\label{eq:omega-norm}
 \omega_d(\cS(z))=\cS(-z)^{-1}.
\end{equation}
In particular, the inversion automorphism preserves the $p$-center. We do not use a rule commuting an antihomomorphism with matrix inversion: such a rule is not generally valid for noncommutative matrix entries.

Let $I,J\subseteq\{1,\ldots,n\}$ be disjoint index sets
and put $K=I\sqcup J$. For subsets $A,B$ of the index
set, write $T_{A,B}(u)$ for the submatrix of $T(u)$
with rows indexed by $A$ and columns indexed by $B$.
We regard $I$ as the set of retained indices and $J$
as the set of indices to be eliminated in the
Schur complement.
Consider the algebra homomorphism
\[
 \theta_{I,K}=\omega_{|K|}\circ\iota_{I,K}\circ\omega_{|I|}.
\]
Since both inversions here are automorphisms with spectral sign change, applying the maps to the generating matrix in rank $|I|$ gives
\begin{align*}
 \theta_{I,K}(T(u))
 &=\big((T_{K,K}(u)^{-1})_{I,I}\big)^{-1}\\
 &=T_{I,I}-T_{I,J}T_{J,J}^{-1}T_{J,I}=:Q(u).
\end{align*}
The second equality is the noncommutative block inverse formula, with the indicated product order. Applying \eqref{eq:omega-norm} twice yields
\begin{align*}
 \theta_{I,K}(\cS(z))
 &=\big((\cS_{K,K}(z)^{-1})_{I,I}\big)^{-1}\\
 &=\cS_{I,I}-\cS_{I,J}\cS_{J,J}^{-1}\cS_{J,I}.
\end{align*}
The left hand side is precisely the entrywise norm of $Q(u)$, by functoriality of the fixed-entry products for algebra homomorphisms. Thus $Q$ is an RTT matrix and its norm is the classical Schur complement. The inclusion from rank $|K|$ into rank $n$ again commutes with the entrywise norm. Taking $J$ to be the preceding blocks and $I$ the current diagonal block proves \eqref{eq:blockDnorm}. The case $J=\varnothing$ is just principal submatrix restriction.

For the adjacent upper block, eliminate the preceding
blocks and write the remaining relevant two-block
submatrix as
$\left(\begin{smallmatrix}D&C\\ B&H\end{smallmatrix}\right)$.
The upper Gauss block is $D^{-1}C$.
Fix a row index $i$ in the diagonal block $D$ and a
column index $j$ in the succeeding block (using the ambient
matrix indices).
Let $K_0$ be the index set of the diagonal block $D$
with the index $i$ removed. Eliminating the indices
in $K_0$ and retaining $i,j$, we obtain a rank-two RTT
matrix with entries
\[
 q_{ii}=D_{ii}-D_{iK_0}D_{K_0K_0}^{-1}D_{K_0i},
 \qquad
 q_{ij}=C_{ij}-D_{iK_0}D_{K_0K_0}^{-1}C_{K_0j}.
\]
Block elimination in the equation $DX=C$ gives
\[
 (D^{-1}C)_{ij}=q_{ii}^{-1}q_{ij}.
\]
The rank-two identity of \cite[(6.32)--(6.33)]{BT} says that the norm of $q_{ij}$ is the norm of $q_{ii}$ times $(q_{ii}^{-1}q_{ij})^p$. Applying the already established Schur-complement compatibility gives exactly the corresponding entry of the classical upper Gauss block. The lower identity follows by transposition (an antiautomorphism). All these operations use the integral RTT identities and inversion of matrices with identity constant term; no division by $2$ is involved.
\end{proof}

\subsection{The determinant norm identity}
\begin{proof}[Proof of \eqref{eq:detintro}]
For the scalar-block Gauss decomposition, Lemma~\ref{lem:block-norm} gives $\mathcal D_i(u^p-u)=B_i(u)$, where $B_i(u)=\prod_{a\in\FF_p}D_i(u-a)$. The two unipotent Gauss factors have determinant one, so $\det\cS(u^p-u)=\prod_i B_i(u)$. On the quantum side, the Gauss factorization of the quantum determinant gives $C(u)=\prod_{i=1}^n D_i(u-i+1)$ (see \cite[Sect.~4]{BT}). The diagonal series commute with one another. Hence
\[
 BC(u)=\prod_{i=1}^n B_i(u-i+1)
       =\prod_{i=1}^n B_i(u)=\det\cS(u^p-u).
\]
The second equality holds because each $B_i$ is invariant under integer translation in characteristic $p$. This proves the identity in every prime characteristic.
\end{proof}

\subsection{The intersection and the tensor product presentation}
Write
\[D(z)=\det\cS(z)=1+\sum_{r>0}d_r z^{-r}.\] By \eqref{eq:detintro}, $D(u^p-u)=BC(u)$. As in \eqref{eq:triangular}, the coefficients $d_r$ are related to the coefficients $BC^{(pr)}$ by a unitriangular change. Consequently \eqref{eq:intersection} gives
\begin{equation}\label{eq:interdet}
 H:=Z_{\HC}(Y_n)\cap Z_p(Y_n)=\kk[d_r\mid r>0].
\end{equation}
All these coefficients are Poisson central, also by \eqref{eq:HCzero}. For a direct Poisson--Lie verification, multiply the matrix identity \eqref{eq:rmatintro} on the left by $\cS_1(z)^{-1}$ and take the trace in the first matrix factor; the determinant derivative formula and cyclicity with respect to matrices in that first factor give zero. The resulting equality is $(z-w)\{D(z),\cS(w)\}=0$, which implies the claimed vanishing coefficientwise.

The freeness assertion of \cite[Theorem 5.11 and its proof]{BT} identifies $Z_p(Y_n)$ as a polynomial algebra over $H$ on the remaining Drinfeld $p$-central generators (all off-diagonal root generators to the $p$th power and the diagonal $B_i^{(pr)}$ for $i\geq2$). The same remaining generators are algebraically independent over $Z_{\HC}(Y_n)$ and, together with that subalgebra, generate $Z(Y_n)$. Therefore multiplication is the algebra isomorphism \eqref{eq:tensorintro}. It is Poisson by \eqref{eq:HCzero} and Theorem \ref{thm:main}. This finishes the proof of Theorem \ref{thm:detintro}.

Geometrically, the tensor product decomposition
\eqref{eq:tensorintro} identifies the spectrum of the
full center with the fiber product
\[
 \Spec Z(Y_n)\cong
 \Spec Z_{\HC}(Y_n)
 \times_{\Spec H}\cG.
\]
The morphism from $\cG$ to $\Spec H$ is induced by
the ordinary determinant, while the morphism from
$\Spec Z_{\HC}(Y_n)$ to $\Spec H$ is induced by the
Artin--Schreier norm of the quantum determinant series.
The Harish--Chandra factor carries the zero Poisson
bracket, and the common base is Poisson central
in both factors.

\section{The Poisson centers}\label{sec:casimirs}

\begin{proof}[Proof of Theorem \ref{thm:casimirs}]
Set $A=Z_p(Y_n)$, $B=Z_{\HC}(Y_n)$ and $H=A\cap B$. Write $S_r=(s_{ij}^{(r)})_{i,j}$ and $D(z)=1+\sum_{r>0}d_rz^{-r}$. Expansion of the determinant gives
\begin{equation}\label{eq:trace-triangular}
 d_r=\sum_{i=1}^n s_{ii}^{(r)}+Q_r(S_1,\ldots,S_{r-1})
\end{equation}
for a polynomial $Q_r$ with integral coefficients. Successive elimination of $s_{nn}^{(r)}$ gives polynomial presentations
\begin{equation}\label{eq:cas-coords}
 A=H[x_{ij}^{(r)}],\qquad Z(Y_n)=B[x_{ij}^{(r)}],
 \quad x_{ij}^{(r)}=s_{ij}^{(r)}\ ((i,j)\ne(n,n),\ r>0).
\end{equation}
The second follows from \eqref{eq:tensorintro}. Both $H$ and $B$ are Poisson central. We can therefore treat the two presentations simultaneously, writing $R$ for $H$ or $B$ and $R[x]$ for the corresponding algebra. The case $n=1$ is immediate, so assume $n>1$.

Suppose $f\in\PZ(R[x])$ and some $x$-partial derivative of $f$ is nonzero. Choose the largest $r$ for which this is the case and put $g_{ij}=\partial f/\partial x_{ij}^{(r)}$ for $(i,j)\ne(n,n)$ and $g_{nn}=0$. Denote the matrix $(g_{ij})$ by $G$. Choose $s$ larger than every level of an $x$-variable occurring in $f$ and larger than $r$. In the expression $\{f,s_{kl}^{(s)}\}$ obtained from the chain rule and \eqref{eq:coeffbracket}, only the linear terms of brackets with first argument of level $r$ can contain $x_{ab}^{(r+s-1)}$. Indeed all other terms have level at most $r+s-2$ before and after the elimination \eqref{eq:trace-triangular}. Here the level bound concerns the $x$-variables, not elements of the coefficient ring $R$.

The contribution of the level $r+s-1$ linear terms is the $(k,l)$-entry of $[S_{r+s-1},G^{\mathsf T}]$. The coefficients $g_{ij}$ do not involve the $x$-variables of this level. For $a\ne b$, elimination of $s_{nn}^{(r+s-1)}$ in \eqref{eq:trace-triangular} does not introduce $x_{ab}^{(r+s-1)}$. Thus the coefficient of the latter variable in the zero polynomial $\{f,s_{kl}^{(s)}\}$ is the $(k,l)$-entry of $[E_{ab},G^{\mathsf T}]$. Varying $k,l,a,b$ gives
\[
 [E_{ab},G^{\mathsf T}]=0\qquad(a\ne b).
\]
The common centralizer of these matrix units over the commutative coefficient ring consists of scalar matrices: commuting with $E_{ab}$ forces the off-diagonal entries in column $a$ and row $b$ to vanish and the $aa$ and $bb$ entries to coincide. Since $g_{nn}=0$, we obtain $G=0$, a contradiction. This argument does not require division by $n$.

Consequently, all $x$-partial derivatives of $f$ vanish. The common kernel of these partial derivatives in the polynomial algebra $R[x]$ is $R[x^p]$, by comparison of monomial coefficients in characteristic $p$. Conversely, $R[x^p]$ is Poisson central. Applying this to the two presentations \eqref{eq:cas-coords} proves the theorem, since $H[x^p]=HA^p$ and $B[x^p]=BA^p$.
\end{proof}

\begin{remark}
The use of arbitrarily high coefficients in the proof is essential. At finite level there is no longer a supply of independent higher coefficients; the Casimirs are instead controlled by the determinant of a monic matrix polynomial. We treat this case next.
\end{remark}

\section{Truncations and monic matrix polynomials}\label{sec:finite}

\subsection{The induced Poisson algebra at finite level}
Fix $m\geq1$. Let $I_m$ be the ideal of $A=Z_p(Y_n)$ generated by $s_{ij}^{(r)}$ for $r>m$. In each summand of \eqref{eq:coeffbracket}, the index $r+s-1-a$ is at least $\max(r,s)$, so $I_m$ is a Poisson ideal. Set
\[
 A_m=A/I_m,\qquad L_m(z)=I_n+\sum_{r=1}^m S_rz^{-r},\qquad
 P_m(z)=z^m L_m(z),
\]
where the $S_r$ now denote the matrices of images of the generators. Thus $A_m$ is the polynomial coordinate algebra of the affine space $\mathcal M_m$ of monic $n\times n$ matrix polynomials of degree $m$. Set $N=nm$ and $M=n^2m$, and write
\begin{equation}\label{eq:finite-det}
 \det P_m(z)=z^N+\sum_{i=1}^N d_{m,i}z^{N-i}.
\end{equation}
These coefficients are Casimirs, as images of the coefficients of $D(z)$. The corresponding rational $r$-matrix Poisson variety over $\mathbb C$ is the subject of Shapiro's work \cite{Sh}, which describes its symplectic leaves by Smith normal forms. Here we focus on the modular Poisson centers and the connection with modular Yangians. In particular $\mathcal M_m$ is not a finite jet group with the inherited Poisson structure: the defining ideal here cuts out polynomial series, not a group quotient.

Write $\operatorname{Mat}_n$ for the affine space of
$n\times n$ matrices and $\operatorname{Mat}_n^m$
for its $m$-fold Cartesian product. In the following
lemma, both $\operatorname{Mat}_n^m$ and $\mathcal M_m$
are taken over the field under consideration.
\begin{lemma}\label{lem:factor-dominant}
Over any algebraically closed field, the multiplication morphism
\[
 (X_1,\ldots,X_m)\longmapsto (zI_n+X_1)\cdots(zI_n+X_m)
\]
from $\operatorname{Mat}_n^m$ to $\mathcal M_m$ is dominant and generically \'etale.
\end{lemma}
\begin{proof}
Both spaces have dimension $M$. Choose diagonal factors $zI_n+X_q$ with diagonal entries $z-\lambda_{qi}$, where all $\lambda_{qi}$ are distinct. The $(i,j)$-entry of the differential at these factors is
\[
 \sum_{q=1}^m\left(\prod_{h<q}(z-\lambda_{hi})\right)
 \left(\prod_{h>q}(z-\lambda_{hj})\right)\dot X_{q,ij}.
\]
Suppose that this polynomial vanishes. Evaluating
successively at $z=\lambda_{ki}$ for $k=1,\ldots,m$,
we obtain
\[
 \left(\prod_{h<k}(\lambda_{ki}-\lambda_{hi})\right)
 \left(\prod_{h>k}(\lambda_{ki}-\lambda_{hj})\right)
 \dot X_{k,ij}=0,
\]
since the terms with $q<k$ vanish by induction and
those with $q>k$ contain the factor
$z-\lambda_{ki}$.
By the pairwise distinctness of the $\lambda_{qi}$,
the displayed coefficient is nonzero.
Thus $\dot X_{k,ij}=0$ for every $k,i,j$, and the
differential is injective. Since the source and
target are smooth of the same dimension $M$,
the differential is an isomorphism. The
\'etale criterion therefore implies that the
multiplication morphism is dominant and
generically \'etale.
\end{proof}

\begin{proposition}\label{prop:trunc-real}
Let $Y_{n,\ZZ}^{(m)}$ be the quotient of the integral Yangian by the ideal generated by $T_{ij}^{(r)}$ for $r>m$, and let $Y_n^{(m)}$ be its modular reduction and scalar extension. Then $Y_{n,\ZZ}^{(m)}$ is free over $\ZZ$. The image of $Z_p(Y_n)$ under the quotient map is isomorphic to $A_m$ as a Poisson algebra, where the target center has the divided-commutator bracket of $Y_{n,\ZZ}^{(m)}$.
\end{proposition}
\begin{proof}
Ordered monomials in the surviving generators span the integral quotient. The map \eqref{eq:Phi} with all parameters zero and $m$ factors descends integrally to this quotient, since its matrix series is a polynomial in $u^{-1}$ of degree at most $m$. On the target over $\mathbb Q$, use the ordinary PBW filtration and assign weight $r$ to each surviving $T_{ij}^{(r)}$. Their images have leading symbols given by the coefficients of a product of $m$ generic linear matrix polynomials, with the overall factor $u^{-m}$ removed. Lemma \ref{lem:factor-dominant} implies algebraic independence of these symbols. Taking highest weight terms in any putative linear relation proves independence of the ordered monomials. This proves freeness over $\ZZ$.

In the modular quotient, each entry of $S(u)$ has denominator $(u^p-u)^m$ after clearing denominators in the product \eqref{eq:T}. Its numerator is a polynomial of degree at most $pm$
and is invariant under $u\mapsto u+1$. Every invariant polynomial over a $\kk$-algebra is
a polynomial in $u^p-u$, as follows by successively
subtracting suitable multiples of powers of $u^p-u$,
using the argument in Sect.~\ref{sec:coproduct}. The numerator therefore has degree at most $m$ in $z=u^p-u$. Hence $s_{ij}^{(r)}$ maps to zero for $r>m$.

The remaining images are algebraically independent: their images under the $m$-fold evaluation at zero are coefficients of $\prod_{q=1}^m(I_n+X^{[q]}/z)$ by \eqref{eq:evalSmulti}. The entries of the $X^{[q]}$ freely generate a polynomial algebra, and Lemma \ref{lem:factor-dominant} applies in characteristic $p$. Thus the kernel of the restriction of the quotient map is exactly $I_m$. The quotient is surjective on the underlying Yangian, so images of central elements are central. Lemma \ref{lem:general} applied to the integral quotient map proves compatibility of the two brackets.
\end{proof}

\subsection{Generic rank and rational Casimirs}
Let $K_m=\operatorname{Frac}(A_m)$ and write
$K_m^p$ for its subfield of $p$th powers. The Poisson bivector has generic rank $M-N$ and
\begin{equation}\label{eq:finite-rat}
 \PZ(K_m)=K_m^p(d_{m,1},\ldots,d_{m,N}).
\end{equation}
We prove these statements before addressing polynomial Casimirs.

Take a diagonal point $P_m(z)=\operatorname{diag}(q_1(z),\ldots,q_n(z))$, with $q_i$ monic of degree $m$ and with all $nm$ roots distinct. The differential of the determinant map at this point, restricted to variations of the diagonal entries, sends $(\dot q_i)$ to $\sum_i \dot q_i\prod_{j\ne i}q_j$. It is injective on the $N$-dimensional space where $\deg\dot q_i<m$, by reducing modulo each $q_i$. Hence the determinant differentials are independent generically. As the determinant coefficients are Casimirs, the generic Poisson rank is at most $M-N$.

Multiplying the RTT identity by $z^m w^m$ gives the polynomial identity
\[
 (z-w)\{P_{ij}(z),P_{kl}(w)\}
 =P_{kj}(w)P_{il}(z)-P_{kj}(z)P_{il}(w),
\]
where $P=P_m$. At the diagonal point, the off-diagonal pair $ij,ji$ ($i\ne j$) has bracket kernel
\begin{equation}\label{eq:bezout}
 \frac{q_j(w)q_i(z)-q_j(z)q_i(w)}{z-w}.
\end{equation}
Its coefficient matrix in the two monomial bases of degrees $0,\ldots,m-1$ is invertible. Indeed, evaluate in both variables at the distinct roots of $q_i$; the resulting matrix is diagonal with nonzero entries $q_j(\alpha)q_i'(\alpha)$, and both evaluation matrices are invertible Vandermonde matrices. All other blocks of the bivector at this point vanish except the opposite off-diagonal pairs. Thus the rank at this point is $2m\binom n2=M-N$, proving the generic rank assertion. This argument also works for $p=2$, since the bracket is alternating.

Write $\Omega_{L/F}$ for the module of K\"ahler
differentials of a field extension $L/F$.
Since $\kk$ is perfect and every derivation
annihilates $p$th powers, we have a natural
isomorphism
\[
 \Omega_{K_m/K_m^p}\cong\Omega_{K_m/\kk}.
\]
As $K_m$ is a rational function field of
transcendence degree $M$ over $\kk$, these
spaces have dimension $M$ over $K_m$. The kernel of the map from differentials to Hamiltonian derivations has dimension $N$, and hence is spanned by $\mathrm d d_{m,1},\ldots,\mathrm d d_{m,N}$. Extend these $N$ functions to a $p$-basis of $K_m$ over $K_m^p$ (equivalently, extend their independent differentials to a basis using differentials of field elements). The monomials of exponents $0,\ldots,p-1$ in the resulting $p$-basis form a basis over $K_m^p$. The common kernel of the derivatives in the remaining $p$-basis elements is exactly $K_m^p(d_{m,1},\ldots,d_{m,N})$, by differentiating this expansion. This proves \eqref{eq:finite-rat}.

\subsection{The critical locus of the determinant morphism}
To pass from the field of Casimirs to the polynomial algebra we need a codimension estimate.

\begin{lemma}\label{lem:codim}
The critical locus of the determinant morphism
\[
 \delta:\mathcal M_m\longrightarrow\mathbb A^N,
 \qquad P(z)\longmapsto\det P(z),
\]
if nonempty, has codimension at least three.
\end{lemma}

\begin{proof}
The case $N=1$ is immediate. For
$P(z)=z^mI_n+\sum_{r=1}^m A_rz^{m-r}$, let $C_P$
be its block companion matrix, with identity blocks
on the first block subdiagonal and last block column
$(-A_m,\ldots,-A_1)^{\mathsf T}$.
Then
\[
 \det(zI_N-C_P)=\det P(z).
\]

Let $\mathcal U$ be the open subset of
$\operatorname{Mat}_N\times\operatorname{Mat}_{N\times n}$
consisting of pairs $(C,V)$ for which
\[
 g=(V,CV,\ldots,C^{m-1}V)
\]
is invertible. Expressing $C$ in the basis given by $g$
yields an isomorphism
\[
 \mathcal U\cong GL_N\times\mathcal M_m,
\]
whose inverse sends $(g,P)$ to
$(gC_Pg^{-1},gV_0)$, where $V_0$ consists of the first
$n$ standard basis columns.

The characteristic polynomial morphism
$\chi:\operatorname{Mat}_N\to\mathbb A^N$ has
surjective differential at every cyclic matrix,
as is seen by varying the last column of its
companion form. The noncyclic locus is the image
of the incidence variety
\[
 \{(C,\lambda)\mid
 \operatorname{rank}(C-\lambda I_N)\leq N-2\},
\]
which has dimension $N^2-3$.

Since the projection
$\pi:\mathcal U\to\operatorname{Mat}_N$ is smooth,
the critical locus of $\chi\circ\pi$ has codimension
at least three, if nonempty. Under the above
isomorphism, $\chi\circ\pi$ coincides with
$\delta$ on the second factor.
The result follows.
\end{proof}

\subsection{Polynomial Casimirs}
\begin{proof}[Proof of Theorem \ref{thm:finite}]
The realization and the generic rank statement have been proved above. Write $x_1,\ldots,x_M$ for the entries of $S_1,\ldots,S_m$ in any order and put $R_m=A_m^p[d_{m,1},\ldots,d_{m,N}]$. By \eqref{eq:finite-rat}, the field of fractions of $R_m$ is the Poisson center of $K_m$. We will show that $R_m$ is normal.

The polynomials $d_{m,i}=D_i(x)$ in \eqref{eq:finite-det} have coefficients in $\FF_p$. Since $\kk$ is perfect, $A_m^p=\kk[x_1^p,\ldots,x_M^p]$. Consider the presentation
\begin{equation}\label{eq:normal-ring}
 R_m\cong\kk[y_1,\ldots,y_M,t_1,\ldots,t_N]/
 (t_i^p-D_i(y)\mid 1\leq i\leq N),
\end{equation}
where $y_j\mapsto x_j^p$ and $t_i\mapsto d_{m,i}$. To justify injectivity, the algebra on the right is free over $\kk[y]$ on the monomials in the $t_i$ with exponents less than $p$. Their images are linearly independent over $K_m^p$, by the independence of the determinant differentials proved above. Thus \eqref{eq:normal-ring} is a domain and a complete intersection (the displayed monic equations form a regular sequence).

By the Jacobian criterion over the perfect field $\kk$, the singular locus of \eqref{eq:normal-ring} lies over the locus where $(\partial D_i/\partial y_j)$ has rank less than $N$: derivatives with respect to the $t_i$ are zero. The finite morphism to the $y$-space is a universal homeomorphism, since adjoining these roots is integral and purely inseparable over every residue field. Codimensions are therefore preserved. Lemma \ref{lem:codim} shows that the singular locus has codimension at least three or is empty. The complete intersection is Cohen--Macaulay and regular in codimension one, hence normal by Serre's criterion.

Now $A_m$ is integral over $R_m$, since each $x_j^p\in R_m$. Any polynomial Casimir belongs to $A_m\cap\operatorname{Frac}(R_m)$ by \eqref{eq:finite-rat}; normality forces this intersection to equal $R_m$. Conversely the determinant coefficients and $p$th powers are Casimirs. This proves the equality in Theorem \ref{thm:finite}.
\end{proof}

\begin{corollary}\label{cor:casimir-singular}
For $n\geq2$ the singular locus of $\Spec R_m$, with its reduced
structure, is irreducible of codimension three. It is the inverse image,
as a set under the finite purely inseparable morphism of
\eqref{eq:normal-ring}, of the noncyclic companion locus. For $n=1$,
$R_m=A_m$ is smooth. With the entries of $S_r$ assigned weight $r$, the Hilbert
series of the Poisson center is
\[
 \operatorname{Hilb}_{R_m}(t)=
 \frac{\prod_{i=1}^{N}(1+t^i+\cdots+t^{(p-1)i})}
 {\prod_{r=1}^{m}(1-t^{pr})^{n^2}}.
\]
\end{corollary}

\begin{proof}
By the Jacobian criterion applied to
\eqref{eq:normal-ring}, the singular locus of
$\Spec R_m$ is the inverse image of the critical
locus of the determinant morphism.

The differential of the characteristic polynomial
morphism at $C\in\operatorname{Mat}_N$ has rank
equal to the degree of the minimal polynomial of $C$.
Indeed, the coefficients of $\operatorname{adj}(zI_N-C)$
span the same space as $I_N,C,\ldots,C^{N-1}$,
and the trace pairing is nondegenerate.
Thus its critical locus is precisely the noncyclic
locus.

The incidence variety introduced in the proof of
Lemma~\ref{lem:codim} is isomorphic to the product
of the rank-at-most-$(N-2)$ determinantal variety
with $\mathbb A^1$. It is therefore irreducible of
dimension $N^2-3$. Its projection to
$\operatorname{Mat}_N$ is finite onto the noncyclic
locus, since the eigenvalue parameter satisfies
the monic characteristic polynomial.
Consequently, the noncyclic locus is irreducible
of codimension three.

For $n\geq2$, choose a diagonal monic matrix polynomial
with two diagonal factors sharing a root.
Its block companion matrix is noncyclic, so the
open set $\mathcal U$ from Lemma~\ref{lem:codim}
meets the inverse image of the noncyclic locus.
The product description
$\mathcal U\cong GL_N\times\mathcal M_m$
then shows that the critical locus of the determinant
morphism is irreducible of codimension three.
The universal homeomorphism arising from
\eqref{eq:normal-ring} transfers these properties
to the singular locus of $\Spec R_m$.
For $n=1$, we have $R_m=A_m$, which is smooth.

Finally, $R_m$ is free over $A_m^p$ with basis
\[
 \left\{
 \prod_{i=1}^N d_{m,i}^{a_i}
 \;\middle|\; 0\leq a_i<p
 \right\}.
\]
Since $\deg d_{m,i}=i$ and the $p$th powers of the
entries of $S_r$ have weight $pr$, the stated
Hilbert series follows.
\end{proof}

\begin{corollary}
Let $U\subseteq\mathcal M_m$ be the open locus on which
the Poisson bivector has rank $M-N$ and the differential
of the determinant morphism $\delta$ is surjective.
Every nonempty fiber of the restriction
\[
 \delta|_U:U\longrightarrow\mathbb A^N
\]
is a smooth symplectic variety of dimension
$mn(n-1)$.
\end{corollary}

\begin{proof}
The Hamiltonian tangent space lies in the kernel of the determinant differential by Casimir centrality, and the two dimensions agree. Smoothness follows from the Jacobian criterion. The induced bivector on each such fiber is nondegenerate, with closed inverse two-form by the Jacobi identity.
\end{proof}

\part{Frobenius compatibility for shifted Yangians}

\section{The centers of shifted Yangians}\label{sec:shifted}

\subsection{Centralizer and intersection theorems}
Let $\sigma=(\sigma_{ij})$ be a shift matrix in the sense of \cite{BT}: its entries are nonnegative integers, $\sigma_{ii}=0$, and $\sigma_{ik}=\sigma_{ij}+\sigma_{jk}$ when $i\leq j\leq k$ or $i\geq j\geq k$. We use the standard embedding $Y_n(\sigma)\subset Y_n$ and write
\[
 \mathfrak c_\sigma=\bigoplus_{i,j}\bigoplus_{r\geq\sigma_{ij}}\kk e_{ij}t^r
 \subseteq\mathfrak c=\gl_n[t].
\]
We define the integral form of $\mathfrak c_\sigma$ by
\[
 \mathfrak c_{\sigma,\ZZ}
 =\bigoplus_{i,j=1}^n
  \bigoplus_{r\geq\sigma_{ij}}\ZZ e_{ij}t^r
 \subseteq\gl_n(\ZZ)[t].
\]
Thus
$\mathfrak c_{\sigma,\ZZ}\otimes_{\ZZ}\kk
\cong\mathfrak c_\sigma$. The shifted PBW theorem identifies $\gr Y_n(\sigma)$ with $U(\mathfrak c_\sigma)$ compatibly with the unshifted loop filtration. The integral forms and their reductions are those of \cite[Lemmas 3.2--3.3]{GT}. The integral embedding is compatible with reduction, and the PBW filtrations are saturated. The diagonal generators and the quantum determinant series in the shifted algebra are the same as in the unshifted algebra.

\begin{lemma}\label{lem:shift-centralizer}
One has
\[
 \operatorname{Cent}_{Y_n}(Y_n(\sigma))=Z(Y_n),\qquad
 Z(Y_n(\sigma))=Y_n(\sigma)\cap Z(Y_n).
\]
\end{lemma}
\begin{proof}
First, consider the centralizer of $U(\mathfrak c_\sigma)$
in $U(\mathfrak c)$. Write $S(\mathfrak c)$ for the
symmetric algebra of $\mathfrak c$. By the PBW theorem, $
 \gr_{\mathrm{PBW}}U(\mathfrak c)\cong S(\mathfrak c)$, and thus the leading PBW symbols of elements of the centralizer belong to the invariant subalgebra
$S(\mathfrak c)^{\mathfrak c_\sigma}$, where
$\mathfrak c_\sigma$ acts by adjoint derivations.
Put $h_r=\sum_i e_{ii}t^r$. We claim
\begin{equation}\label{eq:shift-inv}
 S(\mathfrak c)^{\mathfrak c_\sigma}=S(\mathfrak c)^p[h_r\mid r\geq0].
\end{equation}
For $n=1$, \eqref{eq:shift-inv} is immediate.
Assume that $n\geq2$, and use the polynomial coordinates
$h_r$ and $x_{ij}^{(r)}=e_{ij}t^r$ for $(i,j)\ne(n,n)$.

Suppose that $f\in S(\mathfrak c)^{\mathfrak c_\sigma}$
has a nonzero partial derivative with respect to some
$x_{ij}^{(r)}$, and choose $r$ maximal with this
property. Put
\[
 G_{ij}=\frac{\partial f}{\partial x_{ij}^{(r)}}
 \quad ((i,j)\ne(n,n)),\qquad G_{nn}=0.
\]
Choose $s$ larger than every current mode occurring
in $f$ and every entry of $\sigma$.
Comparing the coefficients of the off-diagonal
variables $x_{ab}^{(r+s)}$ in
$\{f,e_{kl}t^s\}=0$ gives
\[
 [G^{\mathsf T},E_{ab}]=0
 \qquad(a\ne b),
\]
where $E_{ab}$ denotes the corresponding matrix unit.
Since the common centralizer of the off-diagonal
matrix units consists of scalar matrices, and
$G_{nn}=0$, we obtain $G=0$, a contradiction.

Thus every partial derivative of $f$ with respect to
the $x_{ij}^{(r)}$ vanishes, proving the inclusion
\[
 S(\mathfrak c)^{\mathfrak c_\sigma}
 \subseteq S(\mathfrak c)^p[h_r\mid r\geq0].
\]
The reverse inclusion follows from the centrality of
the scalar currents and the invariance of $p$th powers.
This proves \eqref{eq:shift-inv}.

The generators of the right-hand side of
\eqref{eq:shift-inv} admit central lifts in
$U(\mathfrak c)$, given by the scalar currents and
the restricted $p$-central elements.
Induction on the PBW degree therefore gives
\[
 \operatorname{Cent}_{U(\mathfrak c)}
 (U(\mathfrak c_\sigma))=Z(U(\mathfrak c)).
\]

Consequently, the leading loop symbol of any element
centralizing $Y_n(\sigma)$ belongs to $Z(U(\mathfrak c))$.
By the equality
$\gr Z(Y_n)=Z(U(\mathfrak c))$ established in \cite{BT},
this symbol admits a central lift in $Y_n$.
Induction on the loop degree proves the first
assertion. Intersecting both sides with $Y_n(\sigma)$
gives the second.
\end{proof}

\begin{proposition}\label{prop:shift-intersection}
Inside the unshifted Yangian one has
\begin{equation}\label{eq:shift-intersection}
 Z_p(Y_n(\sigma))=Y_n(\sigma)\cap Z_p(Y_n).
\end{equation}
\end{proposition}
\begin{proof}
Recall the Drinfeld generators of the $p$-center from \cite[Theorem 5.11]{BT}: the diagonal coefficients $B_i^{(pr)}$ and the $p$th powers of the shifted positive and negative root generators. The former coincide with unshifted diagonal generators. The latter are central in $Y_n$ by Lemma~\ref{lem:shift-centralizer}, and belong to the positive or negative unshifted Drinfeld subalgebra $Y_n^\pm$, respectively. We justify that they lie in the unshifted $p$-center.

For the strictly triangular current subalgebras $\mathfrak n_\pm[t]$, one has
\[
 Z(U(\mathfrak c))\cap U(\mathfrak n_\pm[t])
 =Z_p(U(\mathfrak n_\pm[t])).
\]
Indeed the leading PBW symbols in the intersection belong to $S(\mathfrak n_\pm[t])\cap S(\mathfrak c)^p[h_r]$, which equals $S(\mathfrak n_\pm[t])^p$. This follows either from \eqref{eq:shift-inv} or by restricting its partial derivative argument to strictly triangular variables. Lift these symbols by restricted $p$-central elements and induct. The unshifted positive and negative Drinfeld $p$-central generators lift the resulting current $p$-centers under the loop filtration. A second induction proves $Z(Y_n)\cap Y_n^\pm=Z_p(Y_n)\cap Y_n^\pm$. This gives the forward inclusion of \eqref{eq:shift-intersection}.

For the reverse inclusion, the restricted PBW theorem, with a basis of $\mathfrak c_\sigma$ extended to a basis of $\mathfrak c$, implies
\[
 Z_p(U(\mathfrak c))\cap U(\mathfrak c_\sigma)=Z_p(U(\mathfrak c_\sigma)).
\]
For example, after expanding in restricted PBW monomials, the $p$-central monomials involving any complementary basis element are linearly independent from those supported on $\mathfrak c_\sigma$. The right hand side is precisely the associated graded of the shifted $p$-center by \cite{BT}. Lift the leading loop symbol of any element of the left hand side of \eqref{eq:shift-intersection} (viewed as an element of the intersection) using the shifted $p$-center, subtract, and induct on the degree. This proves the equality.
\end{proof}

\subsection{Poisson brackets and Casimirs}
Put $A_\sigma=Z_p(Y_n(\sigma))$, $B_\sigma=Z_{\HC}(Y_n(\sigma))$ and $H_\sigma=A_\sigma\cap B_\sigma$.

\begin{theorem}\label{thm:shift}
For every shift matrix $\sigma$ and every prime $p$, $A_\sigma$ is a Poisson subalgebra of $Z(Y_n(\sigma))$ and its embedding in $Z_p(Y_n)$ is Poisson. The loop filtration induces the Kac--Radul bracket on $\gr A_\sigma=Z_p(U(\mathfrak c_\sigma))$. Furthermore,
\begin{align}
 \PZ(A_\sigma)&=H_\sigma A_\sigma^p,\label{eq:shift-cas1}\\
 \PZ(Z(Y_n(\sigma)))&=B_\sigma A_\sigma^p.\label{eq:shift-cas2}
\end{align}
\end{theorem}
\begin{proof}
The integral embedding and Lemma~\ref{lem:shift-centralizer} allow the application of Lemma~\ref{lem:general} to central elements. In particular the bracket of two shifted $p$-central elements belongs to $Y_n(\sigma)$ and, by the unshifted bracket theorem, to $Z_p(Y_n)$. Proposition~\ref{prop:shift-intersection} proves Poisson closure. The Harish--Chandra generators have central integral lifts, hence $B_\sigma$ is Poisson central. The loop filtration is compatible with the bracket by saturation, and the associated graded embedding identifies the bracket on $\gr A_\sigma$ with the restriction of \eqref{eq:current}. The same holds for the full center. For lifts in loop degrees $d$ and $e$, take the symbol of the divided commutator in degree $d+e$ (zero if the degree drops). Saturation of the integral filtered pieces identifies this symbol with the divided commutator of the degree-$d$ and degree-$e$ symbols in the integral associated graded algebra. The equality $\gr Z(Y_n(\sigma))=Z(U(\mathfrak c_\sigma))$ from \cite{BT} therefore identifies the graded brackets.

For the Casimirs, use $\xi_{ij}^{(r)}$ for $r\geq\sigma_{ij}$ as in Sect.~\ref{sec:geom}, and put $\tau_r=\sum_i\xi_{ii}^{(r)}$. The shift inequalities ensure that the terms of \eqref{eq:current} belong to this algebra whenever their coefficients are nonzero. The highest-level argument of Sect.~\ref{sec:casimirs}, now testing against all sufficiently high modes, gives
\[
 \PZ(Z_p(U(\mathfrak c_\sigma)))=
 Z_p(U(\mathfrak c_\sigma))^p[\tau_r\mid r\geq0].
\]
In detail, replace one diagonal variable at each level by $\tau_r$. These are Poisson central, and the remaining variables are independent. A nonzero partial derivative of maximal level would, by comparison with off-diagonal variables of arbitrarily high level in \eqref{eq:current}, give a nonscalar derivative matrix centralizing all off-diagonal matrix units. This is impossible by the proof of Lemma~\ref{lem:shift-centralizer}. The kernel of the remaining partial derivatives is exactly the displayed algebra.

The center of $U(\mathfrak c_\sigma)$ is polynomial over $\kk[h_r\mid r\geq0]$ in the $\xi_{ij}^{(r)}$ with $(i,j)\ne(n,n)$: indeed its generators are the scalar currents and the restricted $p$-center, with the relations $\tau_r=h_r^p-h_{pr}$, by restricted PBW and \cite{BT}. The $h_r$ lift to integral central currents and therefore have zero Poisson bracket. The same partial derivative argument gives the Poisson center $\kk[h_r\mid r\geq0]Z_p(U(\mathfrak c_\sigma))^p$.

The leading symbols of $BC^{(p(r+1))}\in H_\sigma$ are $\tau_r$ (by the diagonal product formula in \cite{BT}, or \eqref{eq:detintro} and \eqref{eq:BTsymbol}); the leading symbols of $C^{(r+1)}\in B_\sigma$ are $h_r$. These elements and the $p$th powers supply Poisson-central lifts of the generators of the two graded Poisson centers. The leading symbol of a Poisson-central element must itself be Poisson central. Subtract a homogeneous polynomial in the indicated lifts with that same leading symbol, and induct on the nonnegative loop degree. This proves the reverse inclusions in \eqref{eq:shift-cas1}--\eqref{eq:shift-cas2}. The forward inclusions follow from central lifts and the Leibniz rule.
\end{proof}

For an admissible level $l>\sigma_{1n}+\sigma_{n1}$, set
$\ell_i=l-\sigma_{in}-\sigma_{ni}$, so that $\ell_1\leq\cdots\leq\ell_n$. The truncated shifted Yangian
is the quotient \cite[Sect.~3]{GT}
\[
 Y_{n,l}(\sigma)=Y_n(\sigma)/
 \langle D_1^{(r)}\mid r>\ell_1\rangle.
\]
Here the ideal is two-sided, and $Z_p(Y_{n,l}(\sigma))$ denotes
the image of $Z_p(Y_n(\sigma))$ under the quotient map.

\begin{corollary}\label{cor:shift-trunc}
For every admissible truncation $Y_{n,l}(\sigma)$, the image of $A_\sigma$ is a Poisson subalgebra of its center and the quotient map on $p$-centers is Poisson.
\end{corollary}
\begin{proof}
The quotient maps lift to the free integral forms of \cite[Lemma 3.3]{GT}. Surjectivity ensures that central elements have central images. The claim follows from Lemma~\ref{lem:general} and Theorem~\ref{thm:shift}.
\end{proof}

\begin{remark}
The shifted $p$-center is not asserted to be a Hopf subalgebra. The intersection description gives a restriction of the ambient Poisson bracket without an explicit formula in the shifted Drinfeld generators. The next sections identify this restriction with a coisotropic quotient and give its Gauss-coordinate interpretation.
\end{remark}

\section{Artin--Schreier Gauss coordinates and baby comultiplications}\label{sec:baby}

\subsection{Integral admissible parabolic presentations}
\begin{lemma}\label{lem:integral-parabolic}
For any admissible shape $\nu$ for $\sigma$, the diagonal block coefficients and the admissible adjacent upper and lower root coefficients of the parabolic presentation belong to $Y_{n,\ZZ}(\sigma)$ and generate it over $\ZZ$. The integral inclusion into $Y_{n,\ZZ}$ is saturated.
\end{lemma}

\begin{proof}
Extend the shifted integral PBW family of
\cite[Lemma 3.2]{GT} by the RTT generators
corresponding to the omitted current modes.
The leading loop symbols of the enlarged family
form a $\ZZ$-basis of $\gl_n(\ZZ)[t]$.
Hence, by the PBW theorem and induction on the loop
degree, its ordered monomials form a $\ZZ$-basis of
$Y_{n,\ZZ}$. The monomials involving only shifted
generators form a basis of $Y_{n,\ZZ}(\sigma)$.
Consequently, inside $Y_{n,\mathbb Q}$,
\begin{equation}\label{eq:saturated-parabolic}
 Y_{n,\ZZ}(\sigma)
 =Y_{n,\ZZ}\cap Y_{n,\mathbb Q}(\sigma).
\end{equation}

The parabolic Gauss coefficients belong to
$Y_{n,\ZZ}$, since formal matrix inversion with
identity constant term and matrix multiplication
require no division. By \cite[Sect.~3]{BK}, the specified admissible
generators also belong to $Y_{n,\mathbb Q}(\sigma)$.
Thus \eqref{eq:saturated-parabolic} places them in
$Y_{n,\ZZ}(\sigma)$.

Let $R_{\ZZ}$ be the subalgebra generated by these
coefficients. Their leading loop symbols generate
$\mathfrak c_{\sigma,\ZZ}$ as a Lie algebra:
the remaining admissible current modes are obtained
by iterating the relation
\[
 [e_{ij}t^a,e_{jk}t^b]=e_{ik}t^{a+b},
\]
using the additivity of shifts along monotone paths.
Consequently,
\[
 \gr R_{\ZZ}
 =U(\mathfrak c_{\sigma,\ZZ})
 =\gr Y_{n,\ZZ}(\sigma).
\]
Induction on the nonnegative loop degree now gives
$R_{\ZZ}=Y_{n,\ZZ}(\sigma)$, completing the proof.
\end{proof}

We recall the right and left baby comultiplications
introduced by Brundan and Kleshchev
\cite[Theorem 4.1]{BK}. These are algebra homomorphisms
of the form
\begin{align*}
 \Delta_R:Y_{n,\mathbb Q}(\sigma)
 &\longrightarrow
 Y_{n,\mathbb Q}(\dot\sigma_R)
 \otimes U(\gl_t(\mathbb Q)),\\
 \Delta_L:Y_{n,\mathbb Q}(\sigma)
 &\longrightarrow
 U(\gl_t(\mathbb Q))
 \otimes Y_{n,\mathbb Q}(\dot\sigma_L),
\end{align*}
where $\dot\sigma_R$ and $\dot\sigma_L$ are obtained
from $\sigma$ by decreasing its upper-right and
lower-left crossing shifts, respectively, by one.
In the pyramid realization, these maps correspond
to removing a column of height $t$ from the right
or left of the pyramid, respectively.
For $t=n$, no modification of the shift is required.

\begin{corollary}\label{cor:integral-baby}
Let $\nu=(\nu_1,\ldots,\nu_a)$ be the minimal
admissible shape for $\sigma$, and put $t=\nu_a$.
If $t=n$ or $\sigma_{n-t,n-t+1}>0$, the right baby
comultiplication restricts to an algebra homomorphism
\[
 \Delta_R:Y_{n,\ZZ}(\sigma)
 \longrightarrow
 Y_{n,\ZZ}(\dot\sigma_R)\otimes_{\ZZ}
 U(\gl_t(\ZZ)).
\]
Similarly, if $t=n$ or $\sigma_{n-t+1,n-t}>0$,
the left baby comultiplication restricts to an algebra
homomorphism
\[
 \Delta_L:Y_{n,\ZZ}(\sigma)
 \longrightarrow
 U(\gl_t(\ZZ))\otimes_{\ZZ}
 Y_{n,\ZZ}(\dot\sigma_L).
\]
Both homomorphisms admit reduction modulo every prime $p$.
\end{corollary}

\begin{proof}
Retain the original admissible shape for the modified shift; the shape need not be minimal there. Each formula of the characteristic-zero baby homomorphism is an integral polynomial in the admissible target generators and the matrix units of the removed block, with integral diagonal shifts. Lemma~\ref{lem:integral-parabolic} proves that the formulas take an integral generating family into the specified integral target. Restriction of the characteristic-zero homomorphism is therefore an integral homomorphism. The two integral PBW bases and the enveloping PBW basis identify its reduction with a homomorphism between the desired modular algebras. No division by a prime is used.
\end{proof}

\subsection{Exact formulas for the shifted root series}
We first work in the unshifted Yangian. For a fixed row of a simple upper parabolic block, abbreviate its entries by $E_j^{(r)}$. For $h\geq0$, define
\[
 Y_{j,h}(u)=\sum_{r>h}E_j^{(r)}u^{h-r},\qquad x_{j,h}=E_j^{(h+1)}.
\]
The relation of coefficients of root-series powers to powers of root coefficients is triangular in \cite[Theorem 4.5, (4.11)]{CH}; compare \cite[Theorem 5.4]{BT}. We make this relation explicit in the Artin--Schreier variable, also for shifted tails. Use the same-root relations in \cite[(1.7)]{BKP}; the coefficient identities are integral and so hold in every characteristic. Write $e_j^{(r)}=E_j^{(h+r)}$ for $r\geq1$. On replacing the two original indices by $h+r,h+s$, the first $h$ terms cancel between the two sums of (1.7); reindexing the remaining sums gives
\begin{equation}\label{eq:tail-coeff}
 \begin{split}
 [e_j^{(r)},e_k^{(s)}]={}&\sum_{b=1}^{s-1}e_k^{(b)}e_j^{(r+s-1-b)}
 -\sum_{b=1}^{r-1}e_k^{(b)}e_j^{(r+s-1-b)}.
 \end{split}
\end{equation}
For the coefficient of $u^{-N}$ in $[Y_{j,h}(u),Y_{k,h}(u)]$, sum \eqref{eq:tail-coeff} over $r+s=N$. The two sums cancel by interchanging the summation indices $r,s$, since their summands depend otherwise only on $r+s$. For the commutator with $x_{j,h}$, set $r=1$ in \eqref{eq:tail-coeff} and sum over $s$. Thus
\begin{equation}\label{eq:tailrel}
 [Y_{j,h},Y_{k,h}]=0,\qquad
 [x_{j,h},Y_{k,h}]=Y_{k,h}Y_{j,h}.
\end{equation}
No division by $2$ is involved; in particular these identities do not require the characteristic restriction in the parabolic center theorem of \cite{CH}.

\begin{lemma}\label{lem:tail}
For simple upper root entries in the unshifted Yangian and $h\geq0$,
\begin{equation}\label{eq:tailpower}
 \left(\sum_{r>h}E_j^{(r)}u^{h-r}\right)^p
 =\sum_{r>h}(E_j^{(r)})^p z^{h-r}.
\end{equation}
The lower root version follows by transposition. The identities restrict to a shifted algebra whenever the tail is admissible.
\end{lemma}
\begin{proof}
In an associative algebra of characteristic $p$, if $a$ is in a commutative subalgebra normalized by $x$, the Jacobson formula gives $(x+a)^p=x^p+a^p+(\ad x)^{p-1}(a)$. This is the case of the restricted power formula for an abelian ideal: mixed Lie words with two or more entries from the ideal vanish. Put $x=x_{j,h}$ and $y=Y_{j,h}$. By \eqref{eq:tailrel}, $[x,y]=y^2$, so $(\ad x)^i(y)=i!y^{i+1}$. Using $(p-1)!=-1$ in $\FF_p$ and the Jacobson formula with $-x$ and $uy$, we get
\[
 (uy-x)^p=(u^p-u)y^p-x^p.
\]
Since $Y_{j,h+1}=uY_{j,h}-x_{j,h}$, iteration of this identity gives \eqref{eq:tailpower} in the $u^{-1}$-adic topology; each successive remainder has increasing order at infinity. The transposition antiautomorphism preserves powers and reverses commutators, and transports the entire identity to the lower series. This includes $p=2$.
\end{proof}

Recall the classical Gauss factors $\mathcal E(z)$
and $\mathcal F(z)$ introduced in Sect.~6.1.
By Lemmas~\ref{lem:block-norm} and \ref{lem:tail},
their adjacent block entries satisfy
\[
 \mathcal E_{a;ij}(z)
 =\sum_{r>0}(E_{a;ij}^{(r)})^pz^{-r},
 \qquad
 \mathcal F_{a;ji}(z)
 =\sum_{r>0}(F_{a;ji}^{(r)})^pz^{-r}.
\] Write $\mathcal B_{a;ij}(z)=\mathcal D_{a;ij}(z)$ for the normalized diagonal block norm. For an admissible parabolic presentation of a shifted Yangian the coefficients of its diagonal block norms and the powers of its admissible adjacent root generators belong to $A_\sigma$: they are in the shifted algebra by the definition of admissibility and in the unshifted $p$-center by Lemmas~\ref{lem:block-norm} and \ref{lem:tail}. Proposition~\ref{prop:shift-intersection} then applies. Integral membership and generation are supplied by Lemma~\ref{lem:integral-parabolic}, so the argument includes characteristic two.

\begin{lemma}\label{lem:poisson-gen}
The shifted $p$-center is generated as a Poisson algebra by the coefficients of its normalized diagonal block norms and the powers of its admissible adjacent root generators, for any admissible parabolic presentation.
\end{lemma}
\begin{proof}
The leading loop symbols of the diagonal block norm coefficients are the restricted $p$-center variables for the current modes within the blocks: this follows from the Schur-complement expression in Lemma~\ref{lem:block-norm}, whose nonlinear products have lower loop degree, and \eqref{eq:BTsymbol}. The adjacent root powers give the corresponding $p$-central current symbols by the parabolic leading-symbol formula. All remaining current variables are generated by iterated Lie brackets, using matrix units at the intermediate blocks and the additivity of shifts on monotone paths. Explicitly, for $i<j<k$ and $a\geq\sigma_{ij}$, $b\geq\sigma_{jk}$, the graded bracket is $\{\xi_{ij}^{(a)},\xi_{jk}^{(b)}\}=-\xi_{ik}^{(a+b)}$. Every admissible mode for the latter root occurs since $\sigma_{ik}=\sigma_{ij}+\sigma_{jk}$. The negative roots work in the opposite direction. The graded symbols therefore generate the graded $p$-center as a Poisson algebra. Lift homogeneous Poisson expressions and induct on the loop filtration, beginning at degree zero, to obtain the claim.
\end{proof}

\subsection{Baby comultiplications on central generators}
The baby comultiplications of Brundan--Kleshchev should be distinguished from the more general shifted coproducts of \cite{FKP}; we use specifically the maps associated with removing pyramid columns. We next consider the right baby comultiplication of \cite[Theorem 4.1]{BK}, associated to removing a column of height $t$ from the right of the pyramid. Assume the hypotheses of Corollary~\ref{cor:integral-baby} for the right map and use the minimal admissible shape of the source, with last block of size $t$. Write $\dot\sigma$ for the resulting shift, obtained by subtracting one from the shifts $\sigma_{ij}$ for $i\leq n-t<j$ (with no change for $t=n$). The right map is denoted by $\Delta_R$ and the left map by $\Delta_L$; all formulas are for the integral maps and then their reductions. The reductions and the retained admissible shape are justified by Corollary~\ref{cor:integral-baby}. For $t=n$ the shift is zero, the shape has one block, and the map is the RTT coproduct followed by evaluation. For $t<n$, in the right case let $s$ be the shift for the last adjacent upper root block, so its new shift is $s-1$. Suppress block indices for this root. Put $\widetilde e_{kj}=e_{kj}+(n-t)\delta_{kj}$ and $X_{kj}=e_{kj}^p-\delta_{kj}e_{kj}$. The ordinary baby formula on this root is
\begin{equation}\label{eq:babyE}
 \Delta_R(E_{ij}^{(r)})=\dot E_{ij}^{(r)}\otimes1+
 \sum_{k=1}^t\dot E_{ik}^{(r-1)}\otimes\widetilde e_{kj},\quad r>s.
\end{equation}
Only the last upper root block and the last diagonal block are changed by this right map; the other simple generators have their dotted images. 

\begin{proposition}\label{prop:babyE}
If $t<n$, for the last upper block of a right baby comultiplication, one has
\begin{equation}\label{eq:babyEp}
 \begin{split}
 \Delta_R((E_{ij}^{(r)})^p)={}&(\dot E_{ij}^{(r)})^p\otimes1 + \sum_{k=1}^t(\dot E_{ik}^{(r-1)})^p\otimes X_{kj},\quad r>s.
 \end{split}
\end{equation}
For the last diagonal block (also when $t=n$) one has
\begin{equation}\label{eq:babyDp}
 \Delta_R(\mathcal B_{\rm last}(z))
 =\dot{\mathcal B}_{\rm last}(z)(I_t+X/z),
\end{equation}
where the matrices on the right are in separate tensor factors. The left formulas follow by transposition and reversal of tensor factors.
\end{proposition}
\begin{proof}
For $t<n$, suppress tensor symbols for the upper-root calculation. Put $H=\sum_{r>s}E_{ij}^{(r)}u^{s-r}$, $Y_k=\sum_{r\geq s}\dot E_{ik}^{(r)}u^{s-1-r}$, and $x=\dot E_{ij}^{(s)}$. Then \eqref{eq:babyE} gives $\Delta_R(H)=A-x$ with
\[
 A=uY_j+U,\qquad U=\sum_k Y_k\widetilde e_{kj}.
\]
By \eqref{eq:tailrel}, the $Y_k$ commute, and $[x,Y_k]=Y_kY_j$. Hence $[A,Y_j]=0$ and $[x,A]=Y_j A$. The commutative subalgebra generated by $A,Y_j$ is normalized by $x$, and $(\ad x)^i(A)=i!Y_j^i A$. Therefore
\[
 (A-x)^p=A^p-x^p-Y_j^{p-1}A.
\]
Let $R$ be the commutative coefficient algebra generated by the $Y_k$. In $\gl_t\otimes R$, the matrix $V=\sum_kY_ke_{kj}$ has restricted power $V^{[p]}=Y_j^{p-1}V$, computed by matrix multiplication since only its $j$th column is nonzero. We view $V^p$ instead as the associative power in $U(\gl_t)\otimes R$. The $p$-semilinearity of the map $v\mapsto v^p-v^{[p]}$, and the fact that the shift is integral, imply
\[
 U^p=Y_j^{p-1}U+\sum_kY_k^pX_{kj}.
\]
Indeed the scalar added to $V$ is $(n-t)Y_j$, whose $p$th power is $(n-t)Y_j^p$. As $A^p=u^pY_j^p+U^p$, the result is
\[
 \Delta_R(H^p)=zY_j^p-x^p+\sum_kY_k^pX_{kj}.
\]
Apply \eqref{eq:tailpower} to both tails; the constant term of $zY_j^p$ is $x^p$, which cancels. Comparing coefficients proves \eqref{eq:babyEp}. For \eqref{eq:babyDp}, the ordinary diagonal block formula is multiplication of the dotted diagonal block by $I_t+\widetilde E/u$. This is the evaluation coproduct for an RTT block. Proposition~\ref{prop:cop} and \eqref{eq:evalS} applied to that block give the stated norm formula. The integral shift has zero Artin--Schreier value; this diagonal calculation also covers $t=n$. For the left map use transposition on the source (which interchanges the upper and lower shifts), transposition on both target factors, and interchange the tensor factors. These transport the right formulas to the left formulas of \cite[Theorem 4.1(ii)]{BK}. Each integral antiautomorphism induces an anti-Poisson map on the centers, since it reverses the commutator; the two reversals cancel in the composite, giving the Poisson sign of the left map.
\end{proof}

\begin{theorem}\label{thm:baby}
Under the respective hypotheses of Corollary~\ref{cor:integral-baby}, the right and left baby comultiplications preserve $p$-centers and restrict to Poisson homomorphisms
\begin{align*}
 \Delta_R:A_\sigma&\longrightarrow A_{\dot\sigma}\otimes Z_p(U(\gl_t)),\\
 \Delta_L:A_\sigma&\longrightarrow Z_p(U(\gl_t))\otimes A_{\dot\sigma}.
\end{align*}
\end{theorem}
\begin{proof}
Proposition~\ref{prop:babyE}, the unchanged-generator formulas and Lemma~\ref{lem:poisson-gen} reduce the assertion to compatibility with Poisson operations. The images of the indicated generators are central in the entire tensor target and belong to its tensor product $p$-center. For any pair of elements with such images, Lemma~\ref{lem:general} gives compatibility of the divided commutators, and the bracket on the tensor product $p$-center is closed by Theorem~\ref{thm:shift} and \eqref{eq:KRmatrix}. Induction on Poisson expressions proves the claim without assuming that an arbitrary algebra homomorphism preserves centers. The rectangular step follows from \eqref{eq:mainco} and \eqref{eq:evalS}.
\end{proof}

\section{Modular finite $W$-algebras}\label{sec:W}

\subsection{The natural $p$-center and Hamiltonian reduction}
Let $\mathfrak g=\gl_N$, let $e\in\mathfrak g$ be nilpotent, and use an even pyramid good grading with parabolic $\mathfrak p$, opposite nilpotent Lie subalgebra $\mathfrak m$ and associated unipotent group $M_e$. Set $\chi=(e,-)$ using the trace pairing. We write $W_e=U(\mathfrak g,e)$ for the modular finite $W$-algebra in \cite{GTM,GT}, and $\mathcal S_e=(\chi+\mathfrak m^\perp)/M_e$ for the good transverse slice, with its reduced Lie--Poisson structure. The slice construction in \cite{GTM} identifies the moment level set with $M_e\times\mathcal S_e$ equivariantly. All objects here may be chosen over the prime field. For the chosen grading, the realization of $W_e$ is $U(\mathfrak p)^{\operatorname{tw}(M_e)}$, with the twisted action induced by projection along the left ideal defining the Whittaker quotient. The natural $p$-center, denoted $A_e^{\mathrm{nat}}$, is $Z_p(U(\mathfrak p))^{\operatorname{tw}(M_e)}$. For the pyramid with $n$ rows and $l$ columns, let $\sigma$ be its shift matrix and $\ell_i$ its row lengths, as in Sect.~\ref{sec:shifted}. The modular Brundan--Kleshchev isomorphism \cite[Theorem 4.3]{GTmin} is denoted by $\phi:Y_{n,l}(\sigma)\to W_e$.

\begin{theorem}\label{thm:Wnatural}
The natural $p$-center is Poisson closed for the divided-commutator bracket transported to $W_e$ by $\phi$. There is a Poisson isomorphism
\begin{equation}\label{eq:Wnatural}
 A_e^{\mathrm{nat}}\cong(\cO(\mathcal S_e^{(1)}),-\{-,-\}_{\mathrm{red}}^{(1)}).
\end{equation}
Here the superscript $(1)$ means Frobenius twist, including the bracket on the coordinate ring.
\end{theorem}
\begin{proof}
The integral map $\phi_{\ZZ}$ into $U(\mathfrak p_{\ZZ})$ in \cite[(3.25)]{GT} is compatible with modular reduction. The elements of the natural $p$-center are central in the ambient enveloping algebra. Hence Lemma~\ref{lem:general} identifies their divided-commutator bracket with the ambient one. For $\mathfrak p$, the Kac--Radul formula follows by inclusion into $\gl_N$: the elements $x^p-x^{[p]}$ are central also in $U(\gl_N)$. Thus the algebra isomorphism
\[
 \xi_{\mathfrak p}:S(\mathfrak p)^{(1)}\longrightarrow Z_p(U(\mathfrak p))
\]
is Poisson for the negative linear bracket on the source. By \cite[Lemma 4.6]{GT}, it intertwines the twisted actions (with the Frobenius twist on the source).

Identify $S(\mathfrak p)$ with functions on $\chi+\mathfrak m^\perp$ by restriction. The ideal of this moment level set is generated by $x-\chi(x)$ for $x\in\mathfrak m$ and is coisotropic. The invariant functions admit the unique representatives in $S(\mathfrak p)$ afforded by the direct sum $\mathfrak g=\mathfrak m\oplus\mathfrak p$. Their representatives normalize the moment ideal for the Lie--Poisson bracket, because the functions are invariant under the group $M_e$. As $S(\mathfrak p)$ is a Poisson subalgebra of $S(\mathfrak g)$, their bracket in this algebra represents exactly the reduced bracket. Group invariance of this bracket follows from equivariance of Hamiltonian reduction, not merely infinitesimal invariance. Taking Frobenius twists and applying $\xi_{\mathfrak p}$ identifies the ambient bracket on $A_e^{\mathrm{nat}}$ with the negative reduced bracket. Since $A_e^{\mathrm{nat}}=W_e\cap Z_p(U(\mathfrak p))$ and the integral realization reduces to the embedding of $W_e$, this proves closure for the transported bracket and \eqref{eq:Wnatural}.
\end{proof}

\subsection{Comparison in rectangular type}
We first identify the two $p$-centers in rectangular type directly from the matrix-factorization form of the Miura map. This provides explicit coordinates as well as a special case of the general comparison.

Suppose $e$ has Jordan type $(m^n)$, so $N=mn$ and $Y_{n,l}(\sigma)=Y_n^{(m)}$. Choose the standard rectangular pyramid and let $\mathfrak l=\gl_n^{\oplus m}$ be its Levi subalgebra. The Miura homomorphism $\mu:W_e\to U(\mathfrak l)$ is induced by projection from $U(\mathfrak p)$ followed by the integral diagonal shift, as in \cite[Sects. 8, 12]{BK}. Its normalization can be taken so that
\begin{equation}\label{eq:rect-miura}
 (\mu\circ\phi)(T(u))=\prod_{a=1}^m(I_n+E^{[a]}/u),
\end{equation}
where the factors are ordered by columns in the pyramid. Equivalently the unshifted projection may include integral scalar shifts of the diagonal matrices. The identity with the indicated normalization follows from \cite[Lemma 11.1, (11.3)--(11.5)]{BK}: split into full-height columns, for which the elementary factor is $I_n+E^{[a]}/u$. It holds over the integral forms by torsion-freeness and \cite[(3.25)]{GT}.

\begin{theorem}\label{thm:Wcompare}
For the rectangular pyramid the isomorphism $\phi$ identifies the image of $Z_p(Y_n)$ in $Y_n^{(m)}$ with the natural $p$-center $A_e^{\mathrm{nat}}$. It induces an isomorphism of Poisson algebras
\[
 A_m\xrightarrow{\sim} A_e^{\mathrm{nat}}.
\]
\end{theorem}
\begin{proof}
Write $X^{[a]}_{ij}=(e_{ij}^{[a]})^p-\delta_{ij}e_{ij}^{[a]}$. By \eqref{eq:rect-miura}, the coproduct formula and \eqref{eq:evalS},
\begin{equation}\label{eq:rect-pmiura}
 (\mu\circ\phi)(\cS(z))=\prod_{a=1}^m(I_n+X^{[a]}/z).
\end{equation}
We compare this with the generators of the natural $p$-center. Use the Kazhdan filtration (with degrees divided by two for the even grading) and put $t_{ij}^{(r)}=\gr^{K}_r\phi(T_{ij}^{(r)})$, $1\leq r\leq m$. The $t_{ij}^{(r)}$ freely generate $S(\mathfrak p)^{\operatorname{tw}(M_e)}$: the Drinfeld PBW generators have independent Kazhdan symbols by \cite[Sect. 3.2]{GT}, and the formal Gauss decomposition and its inverse give polynomial transformations of their symbols and the RTT symbols, using the filtration degrees. Alternatively the independence of the $t_{ij}^{(r)}$ follows from the associated graded Miura formula and Lemma~\ref{lem:factor-dominant}; they generate by the filtered RTT PBW theorem and the Kazhdan filtration on the Drinfeld generators. In this alternative, generation follows from the homogeneous Gauss formulas expressing every symbol of a surviving Drinfeld generator in terms of the $t_{ij}^{(r)}$.

By the equivariance statement of \cite[Lemma 4.6]{GT}, the elements $\zeta_{ij}^{(r)}=\xi_{\mathfrak p}((t_{ij}^{(r)})^{(1)})$ generate $A_e^{\mathrm{nat}}$. The projection $\mathfrak p\to\mathfrak l$ is a homomorphism of restricted Lie algebras, so its induced homomorphism on enveloping algebras carries $\xi_{\mathfrak p}$ to $\xi_{\mathfrak l}$ applied to the projected polynomial. Integral scalar shifts of diagonal generators act trivially on their restricted $p$-central expressions, by $(x+c)^p-(x+c)=x^p-x$ for $c\in\FF_p$. Consequently the actual Miura image of $\zeta_{ij}^{(r)}$, not only its leading symbol, is obtained by applying $\xi_{\mathfrak l}$ to the Frobenius twist of the associated graded Miura image of $t_{ij}^{(r)}$. Taking the Kazhdan symbols in \eqref{eq:rect-miura} gives the product of the generic classical matrices; the integral signs and coefficients are unchanged under Frobenius. Therefore
\begin{equation}\label{eq:rect-natmiura}
 I_n+\sum_{r=1}^m(\mu(\zeta_{ij}^{(r)}))_{ij}z^{-r}
 =\prod_{a=1}^m(I_n+X^{[a]}/z).
\end{equation}

For completeness, the Miura map is injective in this case: its associated graded map on the freely generated invariant algebra is the pullback along the multiplication map of Lemma~\ref{lem:factor-dominant}, and hence is injective in every characteristic. Induction on the filtration proves injectivity of the Miura map itself. Comparing \eqref{eq:rect-pmiura} and \eqref{eq:rect-natmiura} gives $\phi(s_{ij}^{(r)})=\zeta_{ij}^{(r)}$ for $1\leq r\leq m$. The generators therefore identify the subalgebras. The bracket compatibility follows from Proposition~\ref{prop:trunc-real} and Theorem~\ref{thm:Wnatural}.
\end{proof}

\begin{corollary}
In rectangular type, the Frobenius-twisted transverse slice, equipped with the negative reduced bracket, is Poisson isomorphic to $\mathcal M_m$. Its symplectic rank strata are consequently described by Theorem~\ref{thm:smith}.
\end{corollary}

\subsection{A reflection property for the Miura homomorphism}
The finite Miura embedding of \cite[Sect.~11]{BK} is the input for our general comparison. We show that membership in the Levi $p$-center detects membership in the natural $p$-center.

Write $\mathfrak p=\mathfrak l\oplus\mathfrak u$ for the parabolic in the pyramid grading, with Levi $\mathfrak l=\bigoplus_{a=1}^l\gl_{q_a}$, where $q_a$ are the column heights. The Miura homomorphism $\mu:W_e\to U(\mathfrak l)$ is the restriction of the projection from $U(\mathfrak p)$ followed by the usual integral diagonal character shift. The shift is trivial on the Levi $p$-center, since $(x+c)^p-(x+c)=x^p-x$ for $c\in\FF_p$. We use the Kazhdan filtration divided by two (the pyramid grading is even), and denote the coordinate algebra of the transverse slice by $R=\cO(\mathcal S_e)$.

\begin{lemma}\label{lem:miura-etale}
The classical Miura morphism $\mathfrak l\to\mathcal S_e$, $h\mapsto[e+h]$, is dominant and generically \'etale. The associated graded Miura homomorphism is the injective pullback of this morphism.
\end{lemma}
\begin{proof}
Under the trace pairing, the moment level set is $e+\mathfrak m^\perp=e+\mathfrak l+\mathfrak m$. The product decomposition in \cite{GTM} identifies the tangent kernel of the quotient with $[\mathfrak m,e+h]$. The associated graded projection $S(\mathfrak p)\to S(\mathfrak l)$ is restriction to $e+\mathfrak l$; the diagonal shift contributes only terms of lower degree. This proves the assertion concerning the associated graded map, except for injectivity.

Choose $h=\operatorname{diag}(c_1I_{q_1},\ldots,c_l I_{q_l})$ with all $c_a$ distinct. The projection of $\ad(e+h)$ from $\mathfrak m$ to $\mathfrak m$ along $\mathfrak l$ is triangular with invertible diagonal blocks: $\ad h$ acts by the nonzero differences of column scalars, and $\ad e$ strictly increases degree. Moreover $[\mathfrak m,e+h]\subseteq\mathfrak m^\perp$ by moment equivariance. Thus
\[
 \mathfrak m^\perp=\mathfrak l\oplus[\mathfrak m,e+h].
\]
The differential of the classical Miura morphism is consequently an isomorphism at $h$. Both the source and target are smooth irreducible affine spaces of dimension $\sum_a q_a^2$ (for the target use the good transverse slice or the PBW theorem). The \'etale criterion at this point gives dominance and generic \'etaleness. In particular the induced inclusion of function fields is finite separable, and the coordinate pullback is injective.
\end{proof}

\begin{lemma}\label{lem:p-intersection}
Let $R\subseteq B$ be domains over a perfect field of characteristic $p$, with $R$ normal. If $\operatorname{Frac}(B)$ is separable algebraic over $\operatorname{Frac}(R)$, then $R\cap B^p=R^p$ inside $B$.
\end{lemma}
\begin{proof}
If $f=g^p\in R$ with $g\in B$, then $g$ is purely inseparable over $\operatorname{Frac}(R)$, hence belongs to that field by separability. The equation $g^p-f=0$ proves integrality over $R$, and normality gives $g\in R$. The converse is immediate.
\end{proof}

\begin{theorem}[Miura reflection]\label{thm:reflection}
For all pyramid shapes and all primes,
\begin{equation}\label{eq:reflection}
 \mu^{-1}(Z_p(U(\mathfrak l)))=A_e^{\mathrm{nat}}.
\end{equation}
\end{theorem}
\begin{proof}
The restricted projection $\mathfrak p\to\mathfrak l$ carries the ambient $p$-center to the Levi $p$-center, and the integral scalar shift fixes that subalgebra. This proves the forward membership of the natural $p$-center. Conversely let $w\in W_e$ have Miura image in the Levi $p$-center. By Lemma~\ref{lem:miura-etale} the leading Kazhdan symbol of $\mu(w)$ is the image of the leading symbol $f\in R$ of $w$. The graded Levi $p$-center is $S(\mathfrak l)^p$, so Lemma~\ref{lem:p-intersection} gives $f\in R^p$. Here $R$ is a polynomial ring by the slice theorem. The construction of the natural $p$-center in \cite[Lemma 4.6]{GT} identifies $\gr^K A_e^{\mathrm{nat}}=R^p$. Thus one can subtract an element of $A_e^{\mathrm{nat}}$ of the same leading degree and symbol as $w$. The Miura image of the difference remains in the Levi $p$-center. Inducting on the nonnegative Kazhdan degree proves \eqref{eq:reflection}. The graded injectivity also proves that $\mu$ itself is injective.
\end{proof}

\subsection{Column removal and the integral Miura map}
\begin{lemma}\label{lem:integral-miura}
Let
\[
 \Psi_{\ZZ}:Y_{n,\ZZ}(\sigma)
 \longrightarrow U(\mathfrak l_{\ZZ})
\]
be the homomorphism obtained by successive column
removals followed by the terminal evaluations,
with tensor factors ordered according to the
columns of the pyramid.
Then
\[
 \Psi_{\ZZ}
 =\pi_{\eta,\ZZ}\circ\phi_{\ZZ}\circ q_{\ZZ},
\]
where $q_{\ZZ}$ is the integral truncation map,
$\phi_{\ZZ}$ is the integral truncated Yangian
realization, and $\pi_{\eta,\ZZ}$ is the integral
Levi projection followed by the diagonal character
shift. This identity remains valid after reduction
modulo every prime $p$.
\end{lemma}

\begin{proof}
By \cite[Lemmas 11.2--11.3, (11.3)--(11.5)]{BK},
the compatibility of column removal with the Miura
projection gives
\[
 \Psi_{\mathbb Q}
 =\pi_{\eta,\mathbb Q}\circ
 \phi_{\mathbb Q}\circ q_{\mathbb Q}.
\]
We show that this identity is defined over $\ZZ$.

At each step, remove an outside column of minimal
height $t<n$. By \cite[(7.6)]{BK}, the corresponding
adjacent shift $\sigma_{n-t,n-t+1}$ for a right
column removal, or $\sigma_{n-t+1,n-t}$ for a left
column removal, is positive. Removing that column
decreases by one precisely the entries $\sigma_{ij}$
with $i\leq n-t<j$ on the right, or $j\leq n-t<i$
on the left, as in \cite[(4.5), (4.6)]{BK}.
Together with the description of minimal admissible shapes in
\cite[Sect.~4]{BK}, this verifies the hypotheses of
Corollary~\ref{cor:integral-baby}.
Since each row meets a full-height column, these
removals preserve all rows of the pyramid.
The remaining rectangular pyramid is treated by
the ordinary iterated RTT coproduct followed by
evaluation at zero. Thus $\Psi_{\ZZ}$ is defined
over $\ZZ$.

On the other hand, $q_{\ZZ}$ and $\phi_{\ZZ}$ are
defined over $\ZZ$ by
\cite[Lemma 3.3, (3.25)]{GT}.
The projection $\pi_{\eta,\ZZ}$ is also integral,
since its diagonal character shifts are integers.
Indeed, for column $a$, the constants occurring
in the truncated Yangian realization and the Miura
projection are, respectively,
\[
 \rho_a=n-q_a-\sum_{b>a}q_b,
 \qquad
 \eta_a=\sum_{b>a}q_b,
\]
by \cite[(9.1)--(9.2), (11.5)]{BK}. Their sum $ \rho_a+\eta_a=n-q_a$
agrees with the scalar shift in the corresponding
baby comultiplication and vanishes for a full-height
column. The off-diagonal matrix units within each Levi block are unchanged.

Consequently, both $\Psi_{\ZZ}$ and
$\pi_{\eta,\ZZ}\circ\phi_{\ZZ}\circ q_{\ZZ}$
take values in the torsion-free algebra
$U(\mathfrak l_{\ZZ})$.
Their equality over $\mathbb Q$ therefore implies
their equality over $\ZZ$, and hence after reduction
modulo every prime $p$.
\end{proof}

\subsection{Comparison for arbitrary pyramids}
\begin{theorem}\label{thm:general-compare}
Let $e$ have arbitrary type $A$ Jordan shape, let $\sigma$ be a compatible shift matrix and $l$ the level. Under the modular Brundan--Kleshchev isomorphism $\phi:Y_{n,l}(\sigma)\to W_e$,
\begin{equation}\label{eq:general-compare}
 \phi(Z_p(Y_{n,l}(\sigma)))=A_e^{\mathrm{nat}}.
\end{equation}
This is an equality of Poisson subalgebras, for the divided-commutator bracket transported through $\phi$.
\end{theorem}
\begin{proof}
Apply Lemma~\ref{lem:integral-miura} to the column-removal composite. At each baby step Theorem~\ref{thm:baby} takes the $p$-center into the tensor product of the modified and removed $p$-centers. After removing all columns of height strictly less than $n$, the remaining rectangle has zero shift, and its ordinary iterated evaluations preserve the $p$-center by Proposition~\ref{prop:cop} and \eqref{eq:evalS}. The one-column case is exactly \eqref{eq:evalS} at $a=0$. All integral scalar shifts fix the Levi $p$-central matrix units. Consequently
\[
 (\mu\circ\phi)(Z_p(Y_{n,l}(\sigma)))\subseteq
 \bigotimes_a Z_p(U(\gl_{q_a}))=Z_p(U(\mathfrak l)).
\]
It follows from Theorem~\ref{thm:reflection} that the left hand side of \eqref{eq:general-compare} is contained in the right hand side.

For the reverse inclusion, equip the truncated shifted Yangian with the canonical filtration, in which each PBW generator of mode $r$ has degree $r$. Under $\phi$ this corresponds to the halved Kazhdan filtration on $W_e$, by the PBW symbols described in \cite[Sect.~3.2]{GT}. The admissible finite PBW family consists of diagonal modes and shifted higher-root modes whose Kazhdan symbols generate $R$ freely. Their $p$-central lifts have symbols equal to the $p$th powers of these symbols: for off-diagonal generators this follows from taking powers in the canonical filtration, and for the diagonal generators from the leading canonical term of $B_i^{(pr)}$, which is $(D_i^{(r)})^p$. Thus the graded image of the truncated shifted $p$-center contains $R^p$. The inclusion just proved and $\gr^K A_e^{\mathrm{nat}}=R^p$ give equality of the associated graded subalgebras. Subtraction and induction on the filtration degree give equality before taking associated graded. Finally the integral realization in $U(\mathfrak p)$ and Lemma~\ref{lem:general} show compatibility of brackets, as the two central elements now have central images in that ambient algebra. This also agrees with Theorem~\ref{thm:Wnatural}.
\end{proof}

\begin{remark}\label{rem:comparison-open}
The proof compares the subalgebras themselves rather than their restricted quotients. The column-removal argument retains every row and uses integral identities; in particular it does not require the odd-characteristic parabolic center theorem of \cite{CH}.
\end{remark}

\subsection*{Rees consequence of the comparison}

Let $Q$ denote either $Y_n(\sigma)$ or
$Y_{n,l}(\sigma)$, equipped with its canonical
filtration $K_\bullet$. Write
$C_Q=\gr^K Q$ and $A_Q=Z_p(Q)$. We claim that
\begin{equation}\label{eq:shift-rees}
 \gr^K A_Q=C_Q^p.
\end{equation}
Indeed, the $p$-central generators have leading
canonical symbols equal to the $p$th powers of the
corresponding PBW symbols. These symbols freely
generate $C_Q^p$, and the corresponding $p$-central
generators generate $A_Q$; hence \eqref{eq:shift-rees}.

Consequently, the Rees algebra
$\mathcal R_K(A_Q)$ is a polynomial central
$\kk[\hbar]$-subalgebra of $\mathcal R_K(Q)$,
whose specialization at $\hbar=0$ is $C_Q^p$.
Sending the Frobenius-twisted PBW coordinates to
the homogenized $p$-central generators therefore
defines a Frobenius-constant lift, as in
Sect.~\ref{sec:geom}.

For the nontruncated shifted Yangian, the canonical
filtration is induced from $Y_n$ (cf. \cite[Theorem 5.2,
Remark 5.3]{BK}). Indeed, the Gauss formulas and the
higher-root commutator recursion give canonical degree
at most $r$ for a PBW generator of mode $r$, since
commutators lower canonical degree by at least one.
Its leading loop symbol is the corresponding current
variable; thus its canonical symbol is the corresponding
RTT coordinate of mode $r$ plus a polynomial in lower modes.
The resulting algebraic independence proves strictness
of the embedding. In the truncated case, the surviving
$p$-central generators have independent canonical
symbols generating the target graded $p$-center.
Every element of filtered degree at most $d$ in the
target is therefore a polynomial of weighted degree
at most $d$ in these generators. The same polynomial
in their lifts proves strictness of the quotient map
on $p$-centers.

It follows from the unshifted calculation in
Sect.~\ref{sec:geom} that the divided-commutator
bracket on $A_Q$ lowers the canonical degree by
at least $p$. Thus the Rees bracket on
$\mathcal R_K(A_Q)$ is divisible by $\hbar^p$.
Under relative Frobenius, its normalization
\[
 \hbar^{-p}\{-,-\}_p
\]
specializes at $\hbar=0$ to the negative
Frobenius-twisted semiclassical bracket on $C_Q$.

Finally, in the truncated case,
Theorem~\ref{thm:general-compare} and the
canonical--Kazhdan filtration correspondence give
an identification
\[
 \mathcal R_K(Z_p(Y_{n,l}(\sigma)))
 \cong \mathcal R_K(A_e^{\mathrm{nat}}).
\]
This identification is independent of the choice
of generators used to construct the Frobenius lift.

\subsection{A nonrectangular example}
Consider the left-aligned pyramid of row lengths $(1,2)$ with $\sigma_{12}=1$ and $\sigma_{21}=0$. Its right column has height one. The Levi is $\gl_2\oplus\gl_1$; denote the matrix of generators of $\gl_2$ by $\left(\begin{smallmatrix}a&b\\c&d\end{smallmatrix}\right)$ and the generator of $\gl_1$ by $h$. Write $\psi=\mu\circ\phi$. The right baby formulas, followed by the evaluation of the remaining $\gl_2$ column, give
\begin{align*}
 \psi(D_1^{(1)})&=a,& \psi(F_1^{(1)})&=c,\\
 \psi(D_2^{(1)})&=d+h+1,& \psi(E_1^{(2)})&=b(h+1)-ab,\\
 \psi(D_2^{(2)})&=d(h+1)-cb.&&
\end{align*}
For instance the dotted scalar Gauss entries are
\[
 \dot D_1(u)=1+a/u,\quad \dot E_1(u)=(1+a/u)^{-1}b/u,
\]
\[
 \dot D_2(u)=1+d/u-(c/u)(1+a/u)^{-1}(b/u).
\]
The right baby map multiplies $\dot D_2(u)$ by $1+(h+1)/u$, and sends the admissible $E_1^{(2)}$ to $\dot E_1^{(2)}+\dot E_1^{(1)}(h+1)$; these are precisely the above formulas. Define the commuting Levi $p$-central elements
\[
 A=a^p-a,\quad B=b^p,\quad C=c^p,\quad D=d^p-d,\quad H=h^p-h.
\]
Write $\mathcal D_i(z)=1+\sum_{r>0}b_i^{(r)}z^{-r}$ for the scalar-block norms in Artin--Schreier coordinates. The corresponding formulas on the five admissible $p$-central generators are
\begin{align*}
 \psi(b_1^{(1)})&=A,& \psi((F_1^{(1)})^p)&=C,\\
 \psi(b_2^{(1)})&=D+H,& \psi((E_1^{(2)})^p)&=BH-AB,\\
 \psi(b_2^{(2)})&=DH-CB.&&
\end{align*}
Indeed the dotted classical Gauss diagonal series are $1+A/z$ and $1+D/z-(C/z)(1+A/z)^{-1}(B/z)$, and the latter is multiplied by $1+H/z$. The upper root formula is Proposition~\ref{prop:babyE} and the first two modes of $(1+A/z)^{-1}B/z$. The lower root is unchanged. These identities also follow by direct calculation in the Levi enveloping algebra. In particular the example exhibits the cancellation of the scalar shift and the lower-mode terms in characteristic two. It illustrates the nonrectangular comparison without relying on the rectangular determinant formula.

\section{Homogeneous spaces and geometric truncation}\label{sec:shiftgeo}
\subsection{A coisotropic homogeneous space}
We first treat a one-sided shift. Let $\mu_1\leq\cdots\leq\mu_n$ be integers, and set $\sigma_{ij}=\mu_j-\mu_i$ for $i<j$, and $\sigma_{ij}=0$ otherwise. Write $z^\mu=\operatorname{diag}(z^{\mu_1},\ldots,z^{\mu_n})$. Define the finite-dimensional subgroup
\[
 H_\mu=\cG\cap z^\mu GL_n(\kk[z])z^{-\mu}.
\]
Here the intersection means $\cG(A)\cap z^\mu GL_n(A[z])z^{-\mu}$ on each commutative $\kk$-algebra $A$. It consists of upper unitriangular matrices with $ij$ entry of the form $\sum_{r=1}^{\mu_j-\mu_i}h_{ij}^{(r)}z^{-r}$ for $i<j$; the diagonal is the identity. The bound is additive along monotone paths, so it is preserved by products and inverses. Let $\mathcal W_\mu=\cG/H_\mu$ be the right-coset quotient. With our antidominant convention, $\mathcal W_\mu$
identifies with the orbit of the point represented by
$z^\mu$ in the thick affine Grassmannian under the
action of the negative loop group $\cG$;
see \cite{KWWY} for the characteristic-zero setting. We use the affine group functor and its explicit quotient coordinates below, without requiring a construction of the full thick Grassmannian.

Write $L=F^{\rm cl}D^{\rm cl}E^{\rm cl}$ for ordinary scalar-block Gauss coordinates on $\cG$. Right multiplication by $H_\mu$ leaves the diagonal and lower factors fixed. There is a unique element $h\in H_\mu$ such that the upper factor of $Lh$ satisfies
\begin{equation}\label{eq:normalized}
 \overline E_{ij}^{(r)}=0,\quad i<j,\quad 1\leq r\leq\mu_j-\mu_i.
\end{equation}
In fact $(E^{\rm cl}h)_{ij}=E^{\rm cl}_{ij}+h_{ij}+\sum_{i<k<j}E^{\rm cl}_{ik}h_{kj}$. Beginning with the first superdiagonal and increasing $j-i$, choose each low coefficient of $h_{ij}$ to cancel the corresponding coefficient of the remaining sum. This determines the coefficients uniquely over every commutative base ring. The recursion expresses each coefficient of $h$
and of the normalized upper factor as a polynomial
in finitely many original Gauss coordinates.
The inverse construction is also polynomial, since
$h$ is upper unitriangular. Thus it gives a product decomposition of affine schemes, the normalized representative times $H_\mu$. In particular $\cO(\mathcal W_\mu)=\cO(\cG)^{H_\mu}$ is freely generated by all diagonal and lower Gauss coordinates and the normalized upper coordinates of mode $r>\mu_j-\mu_i$.

\begin{lemma}\label{lem:coisotropic}
The subgroup $H_\mu$ is coisotropic for the negative RTT bracket; the quotient $\mathcal W_\mu$ has a quotient Poisson structure.
\end{lemma}
\begin{proof}
Write $b_{ij}=\max(\mu_j-\mu_i,0)$ and denote the matrix coefficients of $L$ by $l_{ij}^{(r)}$. The ideal of the subgroup is generated by $l_{ij}^{(r)}$ for $r>b_{ij}$. The bracket of two such generators, of modes $r,s$, has terms $l_{kj}^{(a)}l_{il}^{(b)}$ with $a+b=r+s-1$. For a nonzero product on $H_\mu$, including the possible constant diagonal factors, one must have $a\leq\mu_j-\mu_k$ and $b\leq\mu_l-\mu_i$. Consequently
\[
 a+b\leq(\mu_j-\mu_i)+(\mu_l-\mu_k)\leq b_{ij}+b_{kl}.
\]
This contradicts $r>b_{ij}$ and $s>b_{kl}$. Thus $I=I(H_\mu)$ satisfies $\{I,I\}\subseteq I$. Put $B=\cO(\cG)$. For right-invariant $f,g\in B$, one has $\Delta f\equiv f\otimes 1$ and $\Delta g\equiv g\otimes 1$ modulo $B\otimes I$. The tensor product Poisson bracket satisfies $\{B\otimes I,B\otimes I\}\subseteq B\otimes I$ by coisotropy, and $\{B\otimes 1,B\otimes I\}\subseteq B\otimes I$. Since $\Delta$ is Poisson, $\Delta\{f,g\}\equiv\{f,g\}\otimes 1$ modulo $B\otimes I$. This is right invariance, proving the quotient assertion.
\end{proof}

\begin{theorem}\label{thm:shiftgeo}
For the one-sided shift just described, the isomorphism of Corollary~\ref{cor:PL} restricts to a Poisson isomorphism
\begin{equation}\label{eq:shiftgeo}
 Z_p(Y_n(\sigma))\cong\cO(\mathcal W_\mu^{(1)}).
\end{equation}
The superscript $(1)$ denotes the Frobenius twist of the model and bracket over the prime field, with the negative RTT sign convention. For arbitrary shift matrices the same conclusion holds after the integral shift-change isomorphism to a one-sided representative.
\end{theorem}
\begin{proof}
By Lemmas~\ref{lem:block-norm}, \ref{lem:tail}
and \ref{lem:poisson-gen}, $A_\sigma$ is identified with
the Poisson subalgebra generated by the diagonal coefficients,
all simple lower-root coefficients, and the simple upper-root
coefficients of mode $r>\mu_{i+1}-\mu_i$.
The first two families are invariant under right multiplication
by $H_\mu$. The third is also invariant, since right multiplication
changes the simple upper-root series only in modes at most
$\mu_{i+1}-\mu_i$. Hence Lemma~\ref{lem:coisotropic} gives
\[
 A_\sigma\subseteq\cO(\cG)^{H_\mu}.
\]

Equip the ambient coordinate algebra with the rescaled loop
filtration, in which a matrix coefficient of mode $r$ has
degree $r-1$. The Gauss factorization and the normalization
recursion show that each quotient generator of mode $r$
differs from the corresponding matrix coefficient by terms
of degree at most $r-2$. Indeed, the coefficients of $h$
of mode $s$ have degree at most $s-1$ by induction, and all
correction terms for the quotient generators involve products
of at least two positive-mode coefficients of total mode $r$.
Thus the leading symbols of the quotient generators are
algebraically independent and coincide with the admissible
current variables. By the shifted PBW theorem,
\[
 \gr A_\sigma=\gr\bigl(\cO(\cG)^{H_\mu}\bigr).
\]
Equality follows by induction on the filtration degree.
Since these identifications are defined over $\FF_p$,
we obtain \eqref{eq:shiftgeo}.

For an arbitrary shift matrix, choose $\mu$ such that
\[
 \mu_{i+1}-\mu_i
 =\sigma_{i,i+1}+\sigma_{i+1,i}.
\]
The shift-change isomorphism of \cite{BK} preserves the
diagonal generators and reindexes the simple root generators.
Both this isomorphism and its inverse preserve the integral
shifted forms and hence induce mutually inverse Poisson
isomorphisms on the full centers by Lemma~\ref{lem:general}.
They carry the diagonal norm generators and the $p$th
powers of the reindexed simple-root generators to the
corresponding generators. By Lemma~\ref{lem:poisson-gen}
they therefore restrict to isomorphisms of the $p$-centers. The result follows from the one-sided case,
with the identification depending on the chosen representative.
\end{proof}

\begin{example}
Let $n=2$ and $\mu=(0,d)$, where $d\geq 0$. Then
\[
 \sigma=\begin{pmatrix}0&d\\0&0\end{pmatrix},
 \qquad
 H_\mu=
 \left\{
 \begin{pmatrix}
 1&\sum_{r=1}^d h_rz^{-r}\\
 0&1
 \end{pmatrix}
 \right\}.
\]
Write the Gauss decomposition of $L\in\cG$ as
\[
 L=
 \begin{pmatrix}1&0\\ f(z)&1\end{pmatrix}
 \begin{pmatrix}d_1(z)&0\\0&d_2(z)\end{pmatrix}
 \begin{pmatrix}1&e(z)\\0&1\end{pmatrix},
\]
where
\[
 d_i(z)=1+\sum_{r\geq1}d_i^{(r)}z^{-r},
 \quad
 e(z)=\sum_{r\geq1}e^{(r)}z^{-r},
 \quad
 f(z)=\sum_{r\geq1}f^{(r)}z^{-r}.
\]
Right multiplication by an element of $H_\mu$ leaves
$d_1(z)$, $d_2(z)$ and $f(z)$ unchanged and replaces
$e(z)$ by $e(z)+\sum_{r=1}^d h_rz^{-r}$.
Taking $h_r=-e^{(r)}$ for $1\leq r\leq d$, we obtain
the unique normalized representative
\[
 \overline L=
 \begin{pmatrix}
 d_1(z)&d_1(z)\overline e(z)\\
 f(z)d_1(z)&d_2(z)+f(z)d_1(z)\overline e(z)
 \end{pmatrix},
 \qquad
 \overline e(z)=\sum_{r>d}e^{(r)}z^{-r}.
\]
Consequently,
\[
 \cO(\mathcal W_\mu)=
 \kk[d_1^{(r)},d_2^{(r)},f^{(r)},e^{(s)}
     \mid r\geq1,\ s>d].
\]
Under the isomorphism of Theorem~\ref{thm:shiftgeo},
the corresponding coordinates on the Frobenius twist
are identified with
\[
 d_i^{(r)}\longmapsto b_i^{(r)},\qquad
 f^{(r)}\longmapsto (F_1^{(r)})^p,\qquad
 e^{(s)}\longmapsto (E_1^{(s)})^p.
\]
\end{example}

\begin{example}
Take $n=3$ and $\mu=(0,1,3)$, so that
$
 \sigma=
 \begin{pmatrix}
 0&1&3\\
 0&0&2\\
 0&0&0
 \end{pmatrix}.
$
Write $x=z^{-1}$ and let
$
 E^{\rm cl}=
 \begin{pmatrix}
 1&e_{12}&e_{13}\\
 0&1&e_{23}\\
 0&0&1
 \end{pmatrix},
 \qquad
 e_{ij}=\sum_{r\geq1}e_{ij}^{(r)}x^r.
$
An element $h\in H_\mu$ has the form
\[
 h=
 \begin{pmatrix}
 1&ax&c_1x+c_2x^2+c_3x^3\\
 0&1&b_1x+b_2x^2\\
 0&0&1
 \end{pmatrix}.
\]
Under right multiplication by $h$, the upper Gauss
coordinates become
\[\overline e_{12}=e_{12}+h_{12},~~ \overline e_{23}=e_{23}+h_{23},~~ \overline e_{13}=e_{13}+h_{13}+e_{12}h_{23}.\]

Writing $[f]_{\leq d}$ for the truncation of $f$ to modes
at most $d$, the unique normalizing choice is
\[h_{12}=-[e_{12}]_{\leq1},~~
 h_{23}=-[e_{23}]_{\leq2},~~
 h_{13}=-[e_{13}+e_{12}h_{23}]_{\leq3}.\]
Consequently, the normalized upper coordinates are
\begin{align*}
 \overline e_{12}^{(r)}&=e_{12}^{(r)}, &&r>1,\\
 \overline e_{23}^{(r)}&=e_{23}^{(r)}, &&r>2,\\
 \overline e_{13}^{(r)}
 &=e_{13}^{(r)}
   -e_{12}^{(r-1)}e_{23}^{(1)}
   -e_{12}^{(r-2)}e_{23}^{(2)}, &&r>3.
\end{align*}
Together with all diagonal and lower Gauss coefficients,
these freely generate $\cO(\mathcal W_\mu)$.

In particular, the normalized higher-root coordinates
are not obtained by simply deleting the inadmissible modes.
However, both correction terms in
$\overline e_{13}^{(r)}$ have rescaled loop degree $r-2$,
whereas $e_{13}^{(r)}$ has degree $r-1$. Hence
$\overline e_{13}^{(r)}$ and $e_{13}^{(r)}$ have the same
leading symbol, illustrating the filtration argument in
Theorem~\ref{thm:shiftgeo}.
\end{example}

\subsection{The truncation ideal}
The analogous semiclassical truncation in characteristic zero is described in \cite[Proposition 4.7]{Top23}. Here the point is that the corresponding Poisson ideal describes the actual modular $p$-center under Artin--Schreier normalization.
For an admissible level $l$ use the row lengths $\ell_i$ introduced in Sect.~\ref{sec:shifted}. Use the normalized diagonal series $\mathcal D_1(z)=1+\sum_{r>0}b_1^{(r)}z^{-r}$ of the scalar-block presentation. Let $J_{\sigma,l}$ be the smallest Poisson ideal of $A_\sigma$ containing $b_1^{(r)}$ for $r>\ell_1$ (not just the ordinary ideal generated by these coefficients).

\begin{theorem}\label{thm:truncgeo}
There is a Poisson algebra isomorphism
\begin{equation}\label{eq:truncgeo}
 Z_p(Y_{n,l}(\sigma))\cong A_\sigma/J_{\sigma,l}.
\end{equation}
\end{theorem}
\begin{proof}
Let $\pi:A_\sigma\to Z_p(Y_{n,l}(\sigma))$ be the
natural surjection and put $K=\ker\pi$.
By definition of the truncation, $D_1^{(r)}=0$
for $r>\ell_1$. In the truncated algebra,
\[
 z^{\ell_1}\mathcal D_1(z)
 =\prod_{a\in\FF_p}(u-a)^{\ell_1}D_1(u-a)
\]
is a polynomial in $u$ of degree at most $p\ell_1$,
invariant under $u\mapsto u+1$. It is therefore a
polynomial in $z$ of degree at most $\ell_1$.
Consequently, $b_1^{(r)}=0$ in the quotient for
$r>\ell_1$. Since $\pi$ is Poisson by
Corollary~\ref{cor:shift-trunc}, we have
$J_{\sigma,l}\subseteq K$.

Equip both algebras with the loop filtration.
By the finite PBW theorem in \cite[Sects.~3--4]{GT},
the associated graded truncated Yangian is the
enveloping algebra of the truncated shifted current
Lie algebra, with basis
\[
 e_{ij}t^a,\qquad
 \sigma_{ij}\leq a<
 \sigma_{ij}+\min(\ell_i,\ell_j).
\]
By \cite[Lemma 2.6]{GT}, the current quotient map is a
homomorphism of restricted Lie algebras, so the
$p$-central elements of the discarded modes map to zero.
The surviving $p$-central elements are algebraically
independent by restricted PBW. Hence the kernel $I$
of the induced map
\[
 \gr A_\sigma\longrightarrow\gr Y_{n,l}(\sigma)
\]
is generated, as an ordinary ideal, by the variables
$\xi_{ij}^{(a)}$ with
$a\geq\sigma_{ij}+\min(\ell_i,\ell_j)$.
Hence
\[
 \gr J_{\sigma,l}\subseteq\gr K\subseteq I.
\]

It remains to show that $I\subseteq\gr J_{\sigma,l}$.
The latter is a Poisson ideal containing
$\xi_{11}^{(a)}$ for all $a\geq\ell_1$.
Suppose that it contains $\xi_{ii}^{(a)}$
for all $a\geq\ell_i$.
Bracketing with the admissible adjacent root variables
and then with the opposite root variables, using
\eqref{eq:current}, gives
\[
 \xi_{i+1,i+1}^{(a)}-\xi_{ii}^{(a)},
 \qquad
 a\geq\ell_i+\sigma_{i,i+1}+\sigma_{i+1,i}
       =\ell_{i+1}.
\]
Since $\ell_{i+1}\geq\ell_i$, induction gives all
$\xi_{ii}^{(a)}$ with $a\geq\ell_i$.
Bracketing these diagonal variables with the
admissible root variables yields all
$\xi_{ij}^{(a)}$ with
$a\geq\sigma_{ij}+\min(\ell_i,\ell_j)$.
Thus $I\subseteq\gr J_{\sigma,l}$.

We conclude that $\gr J_{\sigma,l}=\gr K$.
Induction on the filtration degree now gives
$J_{\sigma,l}=K$, proving the theorem.
\end{proof}

\begin{corollary}\label{cor:allgeo}
With the shift-change convention of Theorem~\ref{thm:shiftgeo}, the identifications of Theorems~\ref{thm:general-compare}, \ref{thm:Wnatural} and \ref{thm:truncgeo} give
\[
 Z_p(Y_{n,l}(\sigma))\cong
 \cO(\mathcal W_\mu^{(1)})/J_{\sigma,l}\cong\cO(\mathcal S_e^{(1)}).
\]
In particular the transverse slice is realized as a closed Poisson subscheme of the indicated homogeneous space.
\end{corollary}

\part{Poisson geometry and modular representation theory}

\section{Smith normal forms and Poisson rank strata}\label{sec:smith}

\subsection{The cotangent map}
Retain the notation of Sect.~\ref{sec:finite}, with $N=nm$ and $M=n^2m$. Put $R=\kk[z]$. For a Laurent series $X$ at infinity,
let $X_+$ denote its polynomial part and
$X_-=X-X_+$ its strictly negative part. At $P\in\mathcal M_m$, put $L=z^{-m}P$ and identify the cotangent space with $\operatorname{Mat}_n(R)_{<m}$ by the pairing
\[
 (A,\dot L)\longmapsto \operatorname{Res}_z\tr(A(z)\dot L(z)),
\]
where the residue denotes the coefficient of $z^{-1}$. The trace pairing on matrix space is nondegenerate in every characteristic. With the convention that the Hamiltonian vector field evaluates $\{f,-\}$ for a covector $\mathrm df$, the map defined by the Poisson bivector is
\begin{equation}\label{eq:smith-ham}
 \pi_P^\sharp(A)=P(AL)_+-(LA)_+P.
\end{equation}
Indeed, contracting the matrix entry version of \eqref{eq:main} in the second spectral parameter against $A(w)$, and expanding $(z-w)^{-1}=\sum_{j\geq0}w^jz^{-j-1}$, gives $L(AL)_--(LA)_-L$ for $\{-,f\}$. Since $L(AL)=(LA)L$, its negative is $L(AL)_+-(LA)_+L$, the variation for our convention $\{f,-\}$. Multiplication by $z^m$ gives \eqref{eq:smith-ham}. The identity can be used with formal Laurent expansions, since each residue in question is a finite sum. The map $A\mapsto (LA)_+$ on matrices of degree less than $m$ is triangular with identity on its diagonal, so it is invertible.

Let $M_P=R^n/PR^n$. Division by the monic matrix polynomial $P$ gives a unique representative of degree less than $m$ for every element of $M_P$, so $\dim M_P=N$.

\begin{lemma}\label{lem:smith-kernel}
There is a linear isomorphism $\ker\pi_P^\sharp\cong\operatorname{End}_R(M_P)$.
\end{lemma}
\begin{proof}
Write $C=(LA)_+$ and $B=(AL)_+$. By \eqref{eq:smith-ham}, $A$ belongs to the kernel if and only if $CP=PB$. Thus $C$ preserves $PR^n$ and defines an endomorphism of $M_P$. Conversely, for every such endomorphism choose the unique matrix representative $C$ of degree less than $m$ by taking reduced representatives of the images of the standard generators. Preservation of $PR^n$ gives $CP=PB$ for a polynomial matrix $B$. Choose the unique $A$ with $(LA)_+=C$. In the Laurent series ring at infinity,
\[
 B=L^{-1}CL=AL-L^{-1}(LA)_-L.
\]
The last summand has strictly negative degree, since both $L$ and $L^{-1}$ have constant term $I_n$ at infinity. Taking polynomial parts shows $B=(AL)_+$, so $A$ is in the kernel. These constructions are mutually inverse.
\end{proof}

\subsection{Rank and symplectic strata}
Let $q_1\mid\cdots\mid q_n$ be the monic Smith invariant factors of $P$, including the invariant factors equal to $1$. Let $\mathcal M_m^{\mathbf q}$ denote the reduced locally closed locus with these fixed invariant factors. We will use the following pointwise result in Sect.~\ref{sec:reps}.

\begin{theorem}\label{thm:smith}
At every point $P\in\mathcal M_m$,
\begin{align}
 \operatorname{rank}\pi_P
 &=mn^2-\sum_{i,j=1}^n\deg\gcd(q_i,q_j)\label{eq:rank-smith}\\
 &=mn(n-1)-2\sum_{i=1}^{n-1}(n-i)\deg q_i.\label{eq:rank-defect}
\end{align}
Every nonempty $\mathcal M_m^{\mathbf q}$ is smooth and irreducible, and is a symplectic Poisson subvariety of dimension equal to \eqref{eq:rank-smith}. In particular, the maximal-rank locus is the locus on which $M_P$ is cyclic.
\end{theorem}
\begin{proof}
Smith normal form identifies $M_P$ with $\bigoplus_i R/(q_i)$. Since
\[
 \dim_{\kk}\operatorname{Hom}_R(R/(q_i),R/(q_j))=\deg\gcd(q_i,q_j),
\]
Lemma~\ref{lem:smith-kernel} gives the first equality. Using the divisibility chain and $\sum_i\deg q_i=N$ gives the second.

Let $C_P$ be the block companion matrix from the proof of Lemma~\ref{lem:codim}; it represents multiplication by $z$ on $M_P$. The Smith invariant factors determine its conjugacy class $\mathcal O$ in $\mathfrak{gl}_N$. Its stabilizer is the group of units in $\operatorname{End}_R(M_P)$, an open subset of a vector space, hence smooth. The orbit is smooth and irreducible of dimension $N^2-\dim\operatorname{End}_R(M_P)$. The open subset of pairs $(C,V)$ used in Lemma~\ref{lem:codim}, restricted to $C\in\mathcal O$, identifies $GL_N\times\mathcal M_m^{\mathbf q}$ with an open subset of $\mathcal O\times\operatorname{Mat}_{N\times n}$. This proves local closedness, smoothness and irreducibility of the stratum, as well as
\[
 \dim\mathcal M_m^{\mathbf q}=Nn-\dim\operatorname{End}_R(M_P).
\]
For the tangent-space assertion, a vector \eqref{eq:smith-ham} corresponds over the dual numbers to
\[
 P+\epsilon(PB-CP)=(I_n-\epsilon C)P(I_n+\epsilon B),\qquad \epsilon^2=0.
\]
The two multiplying matrices are invertible over $R[\epsilon]/(\epsilon^2)$, so this deformation preserves the isomorphism class of the module. Indeed, the left multiplication gives an isomorphism of the quotient modules over the dual numbers, since the right multiplication is an automorphism of the source. Each monic quotient is free with its standard degree-less-than-$m$ frame; the isomorphism induces a change of basis congruent to the identity in these frames, and intertwines multiplication by $z$. Hence the companion matrix deforms within its conjugacy orbit over the dual numbers. Thus the Hamiltonian tangent space is contained in the tangent space of the stratum. Their dimensions agree by \eqref{eq:rank-smith}. Since the stratum is smooth and reduced, tangency at all closed points implies that the bivector restricts to it (locally its ideal is stable under Hamiltonian derivations). The restriction is everywhere nondegenerate. Its inverse two-form is closed by the Jacobi identity, also in characteristic two, where the form is alternating. Finally \eqref{eq:rank-defect} gives the claimed cyclicity criterion.
\end{proof}

\begin{remark}\label{rem:leaves}
Over $\mathbb C$, the Smith strata are the symplectic leaves in Shapiro's description \cite{Sh}, and \eqref{eq:rank-defect} is his Corollary 3.5 after reversing the order of the invariant factors. Theorem~\ref{thm:smith} concerns smooth algebraic symplectic strata and the Hamiltonian tangent distribution in positive characteristic. It does not assert that characteristic-zero Hamiltonian flows, or the scheme-theoretic fibers of the map given by all Casimirs, have the same interpretation in characteristic $p$.
\end{remark}

\begin{corollary}\label{cor:regular}
The maximal-rank locus consists of the matrix polynomials $P$ satisfying
\[
 \operatorname{rank}P(a)\geq n-1\quad\text{for all }a\in\kk.
\]
It is also the smooth locus of the determinant morphism.
\end{corollary}
\begin{proof}
The first condition is equivalent to $q_1=\cdots=q_{n-1}=1$. By Lemma~\ref{lem:codim} the determinant differential is surjective at every such point. Conversely, the characteristic polynomial map on $\operatorname{Mat}_N$ has differential of rank equal to the degree of the minimal polynomial. To see this, use the determinant derivative formula: the coefficients of $\operatorname{adj}(zI_N-C)$ are obtained from $I_N,C,\ldots,C^{N-1}$ by an invertible triangular change of generators, and the trace pairing is nondegenerate. Thus the differential is surjective precisely at cyclic matrices. The smooth projection used in Lemma~\ref{lem:codim} transfers this equivalence to $\mathcal M_m$. The Jacobian criterion gives the last assertion.
\end{proof}

\begin{example}
For $n=m=2$, formula \eqref{eq:rank-defect} is $4-2\deg q_1$. The polynomials $\operatorname{diag}(z^2,(z-1)^2)$, $\operatorname{diag}(z^2,z(z-1))$ and $z^2I_2$ have rank $4$, $2$ and $0$, respectively, in every characteristic. In particular a determinant with repeated roots need not give a rank drop.
\end{example}

\section{Representation-theoretic consequences}\label{sec:reps}

\subsection{PI-degree and divisibility}
Let the Jordan type of $e$ be $\lambda$, with transpose partition $\lambda'$, and set $D=\dim\mathfrak g^e=\sum_j(\lambda'_j)^2$. By the PBW theorem for modular finite $W$-algebras and the results on their centers in \cite[Theorem 4.7]{GT}, $W_e$ is free of rank $p^D$ over its natural $p$-center and its full center is free of rank $p^N$ over that subalgebra. The Kazhdan associated graded algebra is a polynomial algebra, so $W_e$ is a domain. It is a finite module over its center, and hence is a prime PI algebra. Localization at the fraction field of its center gives a central simple algebra of dimension $p^{D-N}$, so
\begin{equation}\label{eq:PIdegree}
 \operatorname{PIdeg}(W_e)=p^{(D-N)/2}.
\end{equation}
In particular, every simple module is finite-dimensional, with dimension at most this number. This PI-degree agrees with that of the corresponding truncated shifted Yangian. Theorem~\ref{thm:general-compare} also identifies its natural $p$-central characters.

\begin{theorem}\label{thm:KW}
Let $V$ be a simple $W_e$-module, with ordinary $p$-character $\eta\in\mathcal S_e$ and natural $p$-central character $\bar\eta=\eta^{(1)}\in\mathcal S_e^{(1)}$ under \eqref{eq:Wnatural}. Then
\begin{equation}\label{eq:KW}
 p^{\operatorname{rank}(\pi_{\bar\eta})/2}\mid\dim V,
 \qquad \operatorname{rank}(\pi_{\bar\eta})=D-\dim\mathfrak g^\eta.
\end{equation}
Here $\mathfrak g^\eta$ is the stabilizer Lie algebra of a representative of the slice point in $\chi+\mathfrak m^\perp$. The rank is that of the negative reduced Poisson structure, which is unchanged by the sign and by the Frobenius twist.
\end{theorem}
\begin{proof}
The moment level set has free $M_e$-action with the equivariant product decomposition from \cite{GTM}. Let $\mathcal O_\eta$ be the coadjoint orbit of the chosen representative. Its stabilizer is smooth in type $A$, since it is a matrix centralizer group. On this orbit the moment-map differential is surjective along the level set: its transpose is the infinitesimal action of $\mathfrak m$, which is injective by the product decomposition. Its kernel is the symplectic orthogonal of the tangent to the $M_e$-orbit. Reduction thus removes $2\dim M_e$ dimensions. More explicitly, the Hamiltonian image on the quotient is the image of that symplectic orthogonal modulo the $\mathfrak m$-orbit tangent space. Indeed, differentials of invariant functions on the level set are precisely the covectors on its quotient; extending them to the ambient affine Lie algebra and applying its Poisson tensor gives tangent vectors to the level set, modulo the $\mathfrak m$-orbit. Conversely, by linear symplectic duality, any vector in the orbit tangent space annihilating the moment differential is obtained in this way. It follows that the reduced rank is $\dim\mathcal O_\eta-2\dim M_e=D-\dim\mathfrak g^\eta$, as $2\dim M_e=\dim G\cdot e=N^2-D$.

Set $d_e=(N^2-D)/2$ and $d_\eta=(N^2-\dim\mathfrak g^\eta)/2$. The reduced form of Skryabin equivalence in \cite[Theorem 9.2 and Remark 9.4]{GTM} gives a matrix algebra isomorphism
\[
 U_\eta(\mathfrak g)\cong\operatorname{Mat}_{p^{d_e}}(W_{e,\eta}),
\]
where $W_{e,\eta}$ is the natural $p$-central reduction. In particular the corresponding simple $U_\eta(\mathfrak g)$-module has dimension $p^{d_e}\dim V$. The Kac--Weisfeiler divisibility theorem for $\gl_N$ (\cite{Pr}, under the standard hypotheses, which hold for $GL_N$) gives divisibility by $p^{d_\eta}$. Dividing by $p^{d_e}$ proves \eqref{eq:KW}.
\end{proof}

\begin{corollary}\label{cor:smith-KW}
Let $V$ be a simple $Y_n^{(m)}$-module whose $p$-central character corresponds to $P\in\mathcal M_m$ with Smith invariant factors $q_1\mid\cdots\mid q_n$. Then
\begin{equation}\label{eq:smith-KW}
 p^{\frac{mn(n-1)}2-\sum_{i=1}^{n-1}(n-i)\deg q_i}\mid\dim V.
\end{equation}
If $P$ is cyclic, then $\dim V=p^{mn(n-1)/2}$.
\end{corollary}
\begin{proof}
Apply Theorem~\ref{thm:Wcompare} to identify the central character, and combine Theorems~\ref{thm:smith} and \ref{thm:KW}. At a cyclic point the divisor equals the PI-degree in \eqref{eq:PIdegree} for the rectangular partition, so equality follows from the PI-degree bound.
\end{proof}

\subsection{The Azumaya locus}
Let $\rho:\Spec Z(Y_n^{(m)})\to\mathcal M_m$ be the finite map induced by the inclusion of its $p$-center. Write $\mathcal M_m^{\mathrm{reg}}$ for the cyclic locus of Corollary~\ref{cor:regular}. We regard Azumaya loci at closed points, or equivalently use their open subschemes.

\begin{corollary}\label{cor:Az}
One has $\rho^{-1}(\mathcal M_m^{\mathrm{reg}})\subseteq\operatorname{Az}(Y_n^{(m)})$. The reverse inclusion can fail.
\end{corollary}
\begin{proof}
By Corollary~\ref{cor:smith-KW}, every simple module above the cyclic locus has dimension equal to the PI-degree, so the Azumaya criterion for prime affine algebras finite over their centers applies (\cite[Chap. III]{BGo}). For strictness, take $m=1$, $n=2$ at the zero $p$-character: the explicit criterion in Theorem~\ref{thm:explicit-smooth} gives Azumaya points with $Q=(u-a)^2$, $a\in\FF_p$, although $P=zI_2$ is noncyclic.
\end{proof}

\subsection{Artin--Schreier geometry of the full rectangular center}
The determinant identity gives an additional explicit presentation. Let $B_m$ be the Harish--Chandra center of $Y_n^{(m)}$. Write
\[
 Q(u)=\prod_{j=0}^{n-1}(u-j)^m C(u)=u^N+\sum_{i=1}^N Q_i u^{N-i}.
\]
All terms are in the truncated Yangian. The quantum determinant formula shows that $Q$ is a monic polynomial, and \cite[Theorem 4.2]{GT} states that its coefficients freely generate $B_m$ and that the full center is free of rank $p^N$ over $A_m$, generated by $A_m$ and $B_m$. The norm of the denominator of $C(u)$ is $(u^p-u)^N$, so \eqref{eq:detintro} becomes
\begin{equation}\label{eq:AS-norm}
 \prod_{a\in\FF_p}Q(u-a)=\det P_m(u^p-u).
\end{equation}
If $Q=\prod_{\alpha=1}^N(u-\lambda_\alpha)$, then the determinant roots on the right are $\lambda_\alpha^p-\lambda_\alpha$, counted with multiplicity.

Let $\mathcal H_N$ denote the affine space of monic scalar polynomials of degree $N$, identified with $\operatorname{Sym}^N(\mathbb A^1)$, and let $a_N:\mathcal H_N\to\mathcal H_N$ be the morphism induced by the Artin--Schreier map on roots. Let $\delta:\mathcal M_m\to\mathcal H_N$ be the determinant morphism.

\begin{proposition}\label{prop:AS-fiber}
There is an isomorphism of affine schemes
\begin{equation}\label{eq:AS-fiber}
 \Spec Z(Y_n^{(m)})\cong\mathcal M_m\times_{\delta,\mathcal H_N,a_N}\mathcal H_N.
\end{equation}
The Poisson bracket on the right hand side is the one induced from the matrix polynomial factor, with the second factor Poisson central. A point $(P,Q)$ is smooth if and only if
\begin{equation}\label{eq:AS-jac}
 \operatorname{im}(\mathrm d\delta_P)+\operatorname{im}(\mathrm da_{N,Q})
 =T_{\delta(P)}\mathcal H_N.
\end{equation}
\end{proposition}
\begin{proof}
The symmetric Artin--Schreier map is finite: adjoining the ordered roots of the target and then their Artin--Schreier preimages is integral over the target coefficient ring, so the source symmetric coefficient ring is integral and finite over it. Its generic degree is $p^N$, since at a polynomial with distinct roots each root has $p$ distinct Artin--Schreier preimages; distinct target roots have disjoint preimages, giving exactly $p^N$ unordered source tuples. Over this open locus the map is \'etale, as is seen after the \'etale base change ordering the distinct roots, where it is a product of \'etale Artin--Schreier covers. Both spaces are smooth of dimension $N$. Finiteness and equidimensionality imply flatness by the Cohen--Macaulay flatness criterion, so $a_N$ is finite locally free of rank $p^N$.

Equation \eqref{eq:AS-norm} and generation of the full center give a surjective homomorphism from the coordinate ring of the fiber product to the full center. Both are locally free $A_m$-modules of rank $p^N$, by base change of the preceding finite flat map and \cite[Theorem 4.2]{GT}. The surjection is therefore an isomorphism. The Poisson assertion follows because all the determinant and Harish--Chandra coefficients are Casimirs. The fiber product has dimension $M$ by finiteness over $\mathcal M_m$ and is cut out in a smooth ambient affine space of dimension $M+N$ by the $N$ coefficient equations $\delta(P)=a_N(Q)$. The Jacobian criterion over the perfect field $\kk$ gives precisely \eqref{eq:AS-jac}.
\end{proof}

\subsection{The general Artin--Schreier fiber product}\label{sec:general-fiber}
The general description of the full center and the equality of the maximal simple-module locus with the smooth locus are now available in the work of Shu and Zeng \cite[Theorems 1.1--1.2]{SZ26}, which removes the sufficiently-large-characteristic restriction of \cite{SZ} under the standard reductive-group hypotheses. For $GL_N$ these hypotheses hold at every prime: its derived group is simply connected, all primes are good in type $A$, and the trace form is invariant and nondegenerate. Using these results, we determine the images of the differentials of the symmetric Artin--Schreier map and the characteristic-polynomial map on the slice. In rectangular type, the resulting criterion is a coprimality condition in Yangian coordinates.

With the usual shifted Harish--Chandra coordinates on the diagonal Cartan, the map from the Harish--Chandra spectrum to the invariant-polynomial base of the natural $p$-center is the symmetric Artin--Schreier map $a_N$. Indeed the restriction to the diagonal Cartan of the $p$-center map is $h_i\mapsto h_i^p-h_i$. The Harish--Chandra shift is integral on these coordinates and has zero Artin--Schreier value. We choose root signs so that the polynomial on the $p$-central side is $D_{\bar\eta}(z)=\det(zI_N+\bar\eta)$, agreeing with \eqref{eq:AS-norm} in rectangular type. Changing both root signs simultaneously gives the equivalent convention $\det(zI_N-\bar\eta)$. In the general slice description from \cite{SZ26}, the base map from the slice is restriction of the characteristic polynomial. Thus, write $\eta\in\mathcal S_e$ for the ordinary $p$-character and $\bar\eta=\eta^{(1)}$ for its image on the Frobenius-twisted slice, using the prime-field model for matrix representatives. In particular $x^p-x^{[p]}$ acts by $\eta(x)^p$ on the corresponding reduced algebra. The fiber product uses $\bar\eta$, not $\eta$; with the chosen root signs, we have the fiber product
\begin{equation}\label{eq:general-fiber}
 \Spec Z(W_e)\cong\mathcal S_e^{(1)}\times_{\mathcal H_N}\mathcal H_N,
 \qquad D_{\bar\eta}=a_N(Q).
\end{equation}
In rectangular type we have already proved the corresponding scheme identity directly in Proposition~\ref{prop:AS-fiber}, independently of the general theorem. Theorem~\ref{thm:general-compare} identifies the natural $p$-central coordinate in \eqref{eq:general-fiber} with the truncated shifted Yangian coordinate. The Harish--Chandra coordinate is Poisson central, and the characteristic coefficients on the slice are Casimirs (by Hamiltonian reduction of conjugation invariants). Consequently the fiber product also describes the divided-commutator Poisson structure with the negative reduced bracket on the first factor.

\subsection{Differential of the symmetric Artin--Schreier map}
Write $Q(u)=\prod_\lambda(u-\lambda)^{r_\lambda}$ over distinct roots. For each image $\beta$ under the Artin--Schreier map, define
\[
 M_\beta=\sum_{\lambda^p-\lambda=\beta}r_\lambda,
 \qquad R_\beta=\max_{\lambda^p-\lambda=\beta}r_\lambda.
\]
Put $D=a_N(Q)=\prod_\beta(z-\beta)^{M_\beta}$ and
\begin{equation}\label{eq:hQ}
 h_Q(z)=\prod_\beta(z-\beta)^{M_\beta-R_\beta}.
\end{equation}
Only images of actual roots occur in the products.

\begin{proposition}\label{prop:AS-diff}
Identify the tangent space to $\mathcal H_N$ at $D$ with $\kk[z]_{<N}$. Then
\begin{equation}\label{eq:AS-diff}
 \operatorname{im}(\mathrm da_{N,Q})=h_Q\kk[z]_{<N-\deg h_Q},
 \qquad \operatorname{rank}(\mathrm da_{N,Q})=\sum_\beta R_\beta.
\end{equation}
\end{proposition}
\begin{proof}
The factorization of $Q$ into its distinct root clusters gives independent formal deformations of the factors, by the coprime-factor (Hensel) lemma. It can also be seen at the tangent level by the Chinese remainder theorem: multiplication of coprime monic factors has an invertible differential. For a single cluster $(u-\lambda)^r$, write the root coordinates locally as $\lambda+x_i$. Artin--Schreier acts on the displacement by $x_i\mapsto x_i^p-x_i$, an automorphism of the formal power series ring with inverse $y_i\mapsto-\sum_{j\geq0}y_i^{p^j}$. The maps are equivariant for $S_r$ and hence induce inverse automorphisms on the symmetric formal power series ring. This ring is the formal power series ring on the elementary symmetric polynomials: decompose a symmetric series into homogeneous symmetric polynomials and apply the fundamental theorem of symmetric polynomials degree by degree, using positive weights for the elementary symmetric functions. This argument does not require averaging by $r!$ and applies even when $p$ divides $r!$. Thus the symmetric Artin--Schreier map for one cluster is formally \'etale and its differential has full image in the space of deformations of $(z-\beta)^r$.

Multiplication of the target factors, which may have coinciding roots, therefore gives full differential image
\[
 \sum_\lambda\frac{D(z)}{(z-\beta)^{r_\lambda}}\kk[z]_{<r_\lambda},
 \qquad \beta=\lambda^p-\lambda.
\]
Identify the tangent space $\kk[z]_{<N}$ with $\kk[z]/(D)$. Each summand is the ideal generated by the indicated divisor of $D$, and their sum is the ideal generated by their greatest common divisor, namely $h_Q$. Its dimension is $N-\deg h_Q=\sum_\beta R_\beta$. This proves both assertions.
\end{proof}

\begin{example}
A polynomial $Q=(u-a)^r$ has surjective Artin--Schreier differential. In contrast, $Q=(u-a)^r(u-a-1)^s$ has differential rank $\max(r,s)$. Thus it is the collision of distinct root clusters, not the occurrence of a repeated root by itself, that causes ramification of the symmetric Artin--Schreier morphism.
\end{example}

\subsection{Differential of the characteristic polynomial}
Let $X\in\gl_N$ with characteristic polynomial $D_X=\det(zI_N-X)$ and minimal polynomial $m_X$. Denote the characteristic-polynomial morphism by $\chi_N:\gl_N\to\mathcal H_N$.

\begin{proposition}\label{prop:char-diff}
One has
\begin{equation}\label{eq:char-diff}
 \operatorname{im}(\mathrm d\chi_{N,X})=
 (D_X/m_X)\kk[z]_{<\deg m_X},\qquad
 \operatorname{rank}(\mathrm d\chi_{N,X})=\deg m_X.
\end{equation}
For the characteristic-polynomial map on a good transverse slice the same formula holds at each matrix representative (with $X=-\bar\eta$ in our sign convention).
\end{proposition}
\begin{proof}
The determinant derivative is $\mathrm d\chi_{N,X}(H)=-\tr(\operatorname{adj}(zI_N-X)H)$. Factor the adjugate as
\[
 \operatorname{adj}(zI_N-X)=(D_X/m_X)\,m_X(z)(zI_N-X)^{-1}.
\]
The latter matrix factor is a polynomial of degree $\deg m_X-1$, since $m_X(X)=0$. Its coefficients are an invertible triangular linear combination of $I,X,\ldots,X^{\deg m_X-1}$, which are linearly independent by the minimal-polynomial definition. The trace form is nondegenerate, so pairing with $H$ can prescribe every coefficient of a polynomial of degree less than $\deg m_X$. This proves the formula on $\gl_N$.

For a good transverse slice realized as $e+\mathfrak v$ with the contracting Kazhdan action, the sum of the tangent space of the conjugacy orbit and the tangent space of the slice is $\gl_N$ at every point. It holds at $e$ by the complement property; the failure locus is closed by the rank criterion and invariant under the Kazhdan action, which is a scalar dilation composed with conjugation. If it were nonempty its closure would contain $e$, a contradiction. The differential of every invariant coefficient annihilates the orbit tangent space, so its image on the slice equals its full image. This proves the assertion, including the sign change $X=-\bar\eta$.
\end{proof}

\subsection{Explicit smoothness and Azumaya criteria}
At a full central point $(\bar\eta,Q)$ as in \eqref{eq:general-fiber}, let $m_{\bar\eta}$ denote the minimal polynomial of $-\bar\eta$. Thus $m_{\bar\eta}$ divides $D_{\bar\eta}$.

\begin{theorem}\label{thm:explicit-smooth}
The full central character $(\bar\eta,Q)$ is smooth if and only if
\begin{equation}\label{eq:explicit-smooth}
 \gcd(D_{\bar\eta}/m_{\bar\eta},h_Q)=1.
\end{equation}
By the maximal simple-module locus theorem of \cite[Theorem 1.1(3)]{SZ26} for $GL_N$ and the Azumaya-locus argument of \cite{SZ}, this is also the criterion for the character to be Azumaya. In the rectangular Yangian coordinates it takes the form
\begin{equation}\label{eq:explicit-Az}
 (P,Q)\in\operatorname{Az}(Y_n^{(m)})
 \quad\Longleftrightarrow\quad\gcd(q_1\cdots q_{n-1},h_Q)=1.
\end{equation}
\end{theorem}
\begin{proof}
By the finite flat property of $a_N$ proved in Proposition~\ref{prop:AS-fiber}, the general fiber product \eqref{eq:general-fiber} has dimension $\dim\mathcal S_e$ and is cut out in the smooth product by the $N$ coefficient equations $D_{\bar\eta}=a_N(Q)$. These equations form a complete intersection, and the Jacobian criterion is surjectivity of the sum of the two differential images. Propositions~\ref{prop:AS-diff} and \ref{prop:char-diff} identify these images with the ideals generated by $h_Q$ and $D_{\bar\eta}/m_{\bar\eta}$ in $\kk[z]/(D_{\bar\eta})$. Their sum is the whole algebra precisely when their greatest common divisor is $1$. This proves \eqref{eq:explicit-smooth}. The Azumaya--smooth locus identification follows from \cite[Theorem 1.1(3) and Sect.~3.4.2]{SZ26}, using the Azumaya-locus argument of \cite{SZ}.

For the rectangular assertion, use the direct presentation \eqref{eq:AS-fiber}. The block companion construction in Lemma~\ref{lem:codim} gives $D_X=\det P=q_1\cdots q_n$ and $m_X=q_n$, since $X$ acts by $z$ on the module presented by $P$. The smooth projection from the open chart of pairs $(X,V)$ used in that lemma shows that the determinant differential on matrix polynomials has the full image of the characteristic-polynomial differential at $X$. Hence $D_X/m_X=q_1\cdots q_{n-1}$ in the preceding argument. The modular Brundan--Kleshchev isomorphism and Theorem~\ref{thm:Wcompare} identify the appropriate central spectra and Azumaya loci. This gives \eqref{eq:explicit-Az}.
\end{proof}

Write $m_{\bar\eta}=\prod_\beta(z-\beta)^{L_\beta}$, so that $L_\beta$ is the largest Jordan block of $-\bar\eta$ at eigenvalue $\beta$. By \eqref{eq:hQ}, the criterion is equivalent to
\begin{equation}\label{eq:Az-jordan}
 \text{for every }\beta,\qquad L_\beta=M_\beta\quad\text{or}\quad R_\beta=M_\beta.
\end{equation}
In other words, at an eigenvalue where the $p$-central matrix has multiple Jordan blocks, the Harish--Chandra multiplicity must be supported at a single root above that eigenvalue. At a cyclic eigenvalue the Harish--Chandra multiplicities may be distributed arbitrarily. This refines the sufficient maximal-rank condition of Corollary~\ref{cor:Az} and explains the existence of Azumaya points over nonregular $p$-characters.

For $\mathfrak{sl}_n$ with $p>n$, Panov obtained a related blockwise smoothness criterion in the proof of \cite[Theorem~5]{Pan}. See also Brown and Gordon \cite{BGram} on ramification and representations of maximal dimension. Here the differential formulas apply to finite $W$-algebras associated with $\gl_N$ in every prime characteristic and yield the Smith invariant factor criterion \eqref{eq:explicit-Az} in rectangular type.

\begin{corollary}\label{cor:Az-count}
The number of distinct Azumaya full central characters above a given natural $p$-central character $\bar\eta$ is
\begin{equation}\label{eq:Az-count}
 \prod_{\beta:L_\beta=M_\beta}\binom{M_\beta+p-1}{p-1}
 \prod_{\beta:L_\beta<M_\beta}p.
\end{equation}
In particular every natural $p$-central character has an Azumaya character above it.
\end{corollary}
\begin{proof}
Each equation $\lambda^p-\lambda=\beta$ has $p$ distinct roots. For $L_\beta=M_\beta$ the multiplicity $M_\beta$ can be distributed among the $p$ roots in $\binom{M_\beta+p-1}{p-1}$ ways. For $L_\beta<M_\beta$, \eqref{eq:Az-jordan} requires all multiplicity to lie at one of the $p$ roots. Choices for distinct $\beta$ are independent and the fiber-product presentation identifies each resulting monic polynomial with a unique full central point. This counts closed points and not lengths of local rings in the fiber.
\end{proof}

\begin{example}
For $Y_2^{(1)}=U(\gl_2)$ at the zero $p$-character, one has $P(z)=zI_2$ and $q_1=q_2=z$. The Harish--Chandra roots belong to $\FF_p$; by \eqref{eq:explicit-Az}, precisely the polynomials $Q=(u-a)^2$, $a\in\FF_p$, give Azumaya points. The remaining polynomials $Q=(u-a)(u-b)$ for distinct $a,b\in\FF_p$ are singular. In particular, the Azumaya points are not characterized by the rank of the Poisson bivector on the $p$-central spectrum alone.
\end{example}

\begin{remark}
The smoothness calculations are independent of the Azumaya theorem and apply in every characteristic. The transfer from smoothness to the Azumaya locus uses \cite{SZ26}, rather than a new proof of its general theorem here. The general Yangian interpretation of the slice coordinates uses Theorem~\ref{thm:general-compare}; the rectangular formula uses the rectangular specialization of the comparison and the directly established fiber product. The divisibility theorem \ref{thm:KW} and the general comparison now express Kac--Weisfeiler divisibility for arbitrary truncated shifted Yangian $p$-central characters as $p^{(D-\dim\mathfrak g^\eta)/2}\mid\dim V$. At the Azumaya characters just described, every simple module has dimension $p^{(D-N)/2}$.
\end{remark}

\section{A rank-two example}
Write
\[
 \begin{gathered}
 \cS(z)=\begin{pmatrix}a(z)&b(z)\\ c(z)&d(z)\end{pmatrix},\\[3pt]
 \begin{array}{ll}a(z)=1+\sum_{r>0}a_rz^{-r},&b(z)=\sum_{r>0}b_rz^{-r},\\
 c(z)=\sum_{r>0}c_rz^{-r},&d(z)=1+\sum_{r>0}d_rz^{-r}.\end{array}
\end{gathered}
\]
For the first-level generators, \eqref{eq:coeffbracket} gives
\begin{align*}
 \{a_1,b_1\}&=-b_1,& \{a_1,c_1\}&=c_1,& \{a_1,d_1\}&=0,\\
 \{d_1,b_1\}&=b_1,& \{d_1,c_1\}&=-c_1,& \{b_1,c_1\}&=d_1-a_1.
\end{align*}
For higher levels, the first nonlinear corrections occur in the brackets of the second-level generators, for example
\[
 \{b_2,c_2\}=d_3-a_3+d_2a_1-d_1a_2.
\]
The two linear terms have loop degree $2p$ and the quadratic terms have loop degree $p$. The associated graded bracket of the second-level generators thus retains just the linear terms. The determinant series $a(z)d(z)-b(z)c(z)$ is Poisson central; its first two coefficients are $a_1+d_1$ and $a_2+d_2+a_1d_1-b_1c_1$. These formulas also apply when $p=2$.

\subsection*{AI methodology}

During the development and preparation of this manuscript,
the authors used ChatGPT (OpenAI) to explore mathematical
ideas and proof strategies, develop and examine mathematical
arguments, assist with computational checks and literature
searches, and draft and refine the exposition.
The authors have independently reviewed the mathematical
arguments and verified the claims and references.
They assume full responsibility for the originality,
correctness, and integrity of the manuscript.


\begin{thebibliography}{99}
\bibitem{BezKal} R. Bezrukavnikov and D. Kaledin, \emph{Fedosov quantization in positive characteristic}, J. Amer. Math. Soc. \textbf{21} (2008), 409--438.
\bibitem{BFN} A. Braverman, M. Finkelberg and H. Nakajima, \emph{Coulomb branches of $3d$ $\mathcal N=4$ quiver gauge theories and slices in the affine Grassmannian}, with appendices by A. Braverman, M. Finkelberg, J. Kamnitzer, R. Kodera, H. Nakajima, B. Webster and A. Weekes, Adv. Theor. Math. Phys. \textbf{23} (2019), 75--166; \href{https://arxiv.org/abs/1604.03625}{arXiv:1604.03625}.
\bibitem{BGram} K. A. Brown and I. Gordon, \emph{The ramification of centres: Lie algebras in positive characteristic and quantised enveloping algebras}, Math. Z. \textbf{238} (2001), 733--779.
\bibitem{BG} K. A. Brown and I. Gordon, \emph{Poisson orders, symplectic reflection algebras and representation theory}, J. Reine Angew. Math. \textbf{559} (2003), 193--216.
\bibitem{BGo} K. A. Brown and K. R. Goodearl, \emph{Lectures on algebraic quantum groups}, Advanced Courses in Mathematics CRM Barcelona, Birkh\"auser, Basel, 2002.
\bibitem{BK} J. Brundan and A. Kleshchev, \emph{Shifted Yangians and finite $W$-algebras}, Adv. Math. \textbf{200} (2006), 136--195.
\bibitem{BKP} J. Brundan and A. Kleshchev, \emph{Parabolic presentations of the Yangian $Y(\gl_n)$}, Commun. Math. Phys. \textbf{254} (2005), 191--220; \href{https://arxiv.org/abs/math/0407011}{arXiv:math/0407011}.
\bibitem{BT} J. Brundan and L. Topley, \emph{The $p$-centre of Yangians and shifted Yangians}, Mosc. Math. J. \textbf{18} (2018), 617--657; \href{https://arxiv.org/abs/1710.04739}{arXiv:1710.04739}.
\bibitem{CH} H. Chang and H. Hu, \emph{The center of modular shifted Yangians and parabolic generators}, J. Algebra \textbf{687} (2026), 195--228; \href{https://arxiv.org/abs/2409.09773}{arXiv:2409.09773}.
\bibitem{CHH} H. Chang, H. Hu and Y. Hu, \emph{Shuffle algebra realizations for modular Yangians}, preprint (2026); \href{https://arxiv.org/abs/2603.23243v4}{arXiv:2603.23243v4}.
\bibitem{CHT} H. Chang, J. Hu, and L. Topley, \emph{Modular representations of the Yangian $Y_2$}, J. London Math. Soc. (2) \textbf{111} (2025), e70056; \href{https://arxiv.org/abs/2403.18727}{arXiv:2403.18727}.
\bibitem{FKP} M. Finkelberg, J. Kamnitzer, K. Pham, L. Rybnikov and A. Weekes, \emph{Comultiplication for shifted Yangians and quantum open Toda lattice}, Adv. Math. \textbf{327} (2018), 349--389.
\bibitem{GTM} S. M. Goodwin and L. Topley, \emph{Modular finite $W$-algebras}, Int. Math. Res. Not. IMRN (2019), no. 18, 5811--5853.
\bibitem{GTmin} S. M. Goodwin and L. Topley, \emph{Minimal dimensional representations of reduced enveloping algebras for $\gl_n$}, Compos. Math. \textbf{155} (2019), 1594--1617; \href{https://arxiv.org/abs/1805.01327}{arXiv:1805.01327}.
\bibitem{GT} S. M. Goodwin and L. Topley, \emph{Restricted shifted Yangians and restricted finite $W$-algebras}, Trans. Amer. Math. Soc. Ser. B \textbf{8} (2021), 190--228; \href{https://arxiv.org/abs/1903.03079}{arXiv:1903.03079}.
\bibitem{KWWY} J. Kamnitzer, B. Webster, A. Weekes, and O. Yacobi, \emph{Yangians and quantizations of slices in the affine Grassmannian}, Algebra Number Theory \textbf{8} (2014), 857--893.
\bibitem{KR} V. G. Kac and A. Radul, \emph{Poisson structure for restricted Lie algebras}, in: The Gelfand Mathematical Seminars, 1996--1999, Birkh\"auser, Boston, 2000, pp. 77--84.
\bibitem{Lon} G. Lonergan, \emph{Steenrod operators, the Coulomb branch and the Frobenius twist}, Compos. Math. \textbf{157} (2021), 2494--2552; \href{https://arxiv.org/abs/1712.03711}{arXiv:1712.03711}.
\bibitem{NTY} B. Nguyen, K. Trampel, and M. Yakimov, \emph{Noncommutative discriminants via Poisson primes}, Adv. Math. \textbf{322} (2017), 269--307.
\bibitem{Pan} A. N. Panov, \emph{Irreducible representations of the Lie algebra $\mathfrak{sl}(n)$ over a field of positive characteristic}, Math. USSR-Sb. \textbf{56} (1987), 19--32.
\bibitem{Pr} A. Premet, \emph{Irreducible representations of Lie algebras of reductive groups and the Kac--Weisfeiler conjecture}, Invent. Math. \textbf{121} (1995), 79--117.
\bibitem{Sh} A. Shapiro, \emph{Poisson geometry of monic matrix polynomials}, Int. Math. Res. Not. IMRN (2016), no. 17, 5427--5453; \href{https://arxiv.org/abs/1405.3909}{arXiv:1405.3909}.
\bibitem{SZ} B. Shu and Y. Zeng, \emph{Centers and Azumaya loci for finite $W$-algebras in positive characteristic}, Math. Proc. Cambridge Philos. Soc. \textbf{173} (2022), 35--66.
\bibitem{SZ26} B. Shu and Y. Zeng, \emph{On the Zassenhaus varieties of finite $W$-algebras in prime characteristic}, Math. Proc. Cambridge Philos. Soc. \textbf{181} (2026), 1095--1115; \href{https://arxiv.org/abs/2603.06940}{arXiv:2603.06940}.
\bibitem{Top23} L. Topley, \emph{One dimensional representations of finite $W$-algebras, Dirac reduction and the orbit method}, Invent. Math. \textbf{234} (2023), 1039--1107.
\bibitem{T} A. Tikaradze, \emph{Rigidity of quantum algebras}, J. London Math. Soc. (2) \textbf{111} (2025), e70118.
\bibitem{WWY} B. Webster, A. Weekes and O. Yacobi, \emph{A quantum Mirkovi\'c--Vybornov isomorphism}, Represent. Theory \textbf{24} (2020), 38--84; \href{https://arxiv.org/abs/1706.03841}{arXiv:1706.03841}.
\end{thebibliography}
\end{document}